\documentclass[12pt,reqno]{amsart}
\usepackage[margin=1in]{geometry}
\usepackage[fleqn,tbtags]{mathtools}
\usepackage[shortlabels]{enumitem}
\usepackage{amssymb,amsthm}
\IfFileExists{mlmodern.sty}{\usepackage{mlmodern}}{\usepackage{lmodern}}
\usepackage{eucal,microtype}
\usepackage[nodisplayskipstretch]{setspace}
\usepackage{xcolor}
\usepackage[colorlinks=true,linkcolor=red,citecolor=blue,urlcolor=red,
  hypertexnames=false]{hyperref}
\makeatletter
\let\amsSubsection\subsection
\newcommand{\subsectionNoToc}{%
  \@startsection{subsection}{\@M}%
    \z@{.5\linespacing\@plus.7\linespacing}{-.5em}%
    {\normalfont\bfseries}}
\renewcommand{\subsection}{%
  \@ifstar{\subsectionNoToc}{\amsSubsection}}
\makeatother

\hypersetup{pdftitle={Pluricanonical extension of compact K\"ahler dlt pair}}
\usepackage[nameinlink,capitalize,noabbrev]{cleveref}
\numberwithin{equation}{section}
\newtheorem{theorem}{Theorem}[section]

\newtheorem{proposition}[theorem]{Proposition}
\newtheorem{lemma}[theorem]{Lemma}

\newtheorem{definition}[theorem]{Definition}
\theoremstyle{remark}
\newtheorem{remark}[theorem]{Remark}
\newcommand{\ddc}{dd^c}

\newcommand{\PSH}{\operatorname{PSH}}
\newcommand{\OO}{\mathcal O}

\newcommand{\arxivref}[1]{\href{https://arxiv.org/abs/#1}{arXiv:#1}}
\title[Continuity of transcendental adjoint classes]{Pluricanonical extension for K\"ahler divisorial log terminal pair}
\date{}

\author[Y. Li]{Yinji Li}
\address{Yinji Li: Institute of Mathematics\\Academy of Mathematics and Systems Science\\Chinese Academy of
		Sciences\\Beijing\\100190\\P. R. China}
\email{liyinji@amss.ac.cn}

\author[Z. Wang]{Zhiwei Wang}
\address{Zhiwei Wang: Laboratory of Mathematics and Complex Systems (Ministry of Education)\\ School of Mathematical Sciences\\ Beijing Normal University\\ Beijing 100875\\ P. R. China}
\email{zhiwei@bnu.edu.cn}

\author[X. Zhou]{Xiangyu Zhou}
\address{Xiangyu Zhou: Institute of Mathematics\\ Academy of Mathematics and Systems Science\\
	and Hua Loo--Keng Key Laboratory of Mathematics\\ Chinese Academy of Sciences\\ Beijing 100190\\ P. R. China}
\email{xyzhou@math.ac.cn}

\author[L. Zhu]{Langfeng Zhu}
\address{Langfeng Zhu: School of Mathematics and Statistics\\ Wuhan University\\  Wuhan 430072 \\ P. R. China}
\email{zhulangfeng@amss.ac.cn}

\begin{document}
\raggedbottom

\begin{abstract}
We solve Cao--P\u{a}un's question on the approximation
of Lelong numbers in pseudoeffective adjoint classes.
As applications, we prove the dlt extension conjecture of Demailly--Hacon--P\u{a}un in the K\"ahler setting and the K\"ahler version of Cao--P\u{a}un's dlt extension theorem.

\end{abstract}
\maketitle
\tableofcontents

\section{Introduction}\label{sec:intro}
The present work study the pluricanonical extension problem in the K\"ahler setting by establishing an approximation result of Lelong numbers in transcendental adjoint classes.

Let $(X,\omega)$ be a compact K\"ahler manifold, $[\eta]\in H^{1,1}(X,\mathbb R)$ be pseudoeffective with a smooth representative $\eta$.
We assume that the transcendental adjoint class $\alpha=c_1(K_X)+[\eta]$ is pseudoeffective.

\begin{theorem}\label{thm:main}
Suppose there exists $\varrho\in\PSH(X,\eta)$ such that
\[
 \int_X e^{-\varrho}\,\omega^n<\infty .
\]
Then for every $m>0$,
\begin{equation}\label{eq:exp integration conver}
   e^{m(V_{\theta_t}-V_\theta)}\longrightarrow1
 \quad  \text{in } L^1(X,e^{-\varrho}\omega^n)
 \quad\text{as }t\downarrow0,  
\end{equation}
where $\theta$ is a smooth representative of $\alpha$, $\theta_t=\theta+t\omega$ represents $\alpha_t=\alpha+t[\omega]$.
Moreover,
\begin{equation}\label{eq:Lelong conver}
     \lim_{t\downarrow0}\sup_{x\in X}
 \big|\nu(V_{\theta_t},x)-\nu(V_\theta,x)\big|=0 .
\end{equation}
\end{theorem}
Theorem~\ref{thm:main} answers affirmatively a question of  Cao--P\u{a}un in \cite[Question~4.2]{CP26}. 
Its first application is a dlt-type extension theorem \cite[Theorem~1.1]{CP26} in the K\"ahler setting.
Throughout this paper, $(Y,\Delta_Y)$ denotes a compact K\"ahler dlt pair, which means $Y$ is a compact normal K\"ahler variety, $\Delta_Y$ is a boundary $\mathbb{Q}$-divisor such that $K_Y+\Delta_Y$ is $\mathbb{Q}$-Cartier and there is a log resolution $\pi':Y'\to Y$ such that the discrepancy coefficient $a(P,Y,\Delta_Y)>-1$ for every $\pi'$-exceptional divisor $P$.

\begin{theorem}\label{thm:dlt}
Suppose that $(Y,\Delta_Y)$ is $\mathbb{Q}$-factorial, \(K_Y+\Delta_Y\) is nef and that \(K_Y+(1-\delta_0)\Delta_Y\)
is pseudoeffective for some \(\delta_0>0\).
Let \(\pi:X\to Y\) be a log resolution and write
\[
 F=\pi^*(K_Y+\Delta_Y),\qquad K_X+S+B=F+E.
\]
Here \(S\) is reduced, \(B,E\) are effective \(\mathbb{Q}\)-divisors,
\(\lfloor B\rfloor=0\), \(E\) is \(\pi\)-exceptional, no two
of \(S,B,E\) have a common component and their union has simple normal crossings. 
Then for every sufficiently divisible integer \(m\geq2\)
the restriction map
\[
 H^0(X,\mathcal O_X(mF))\longrightarrow H^0(S,\mathcal O_X(mF)|_S)
\]
is surjective. Equivalently, every section of \(m(K_X+S+B)|_S\)
in the image of multiplication by \(s_{mE}|_S\) extends to a section
of \(m(K_X+S+B)\) on \(X\).
\end{theorem}

The second application of Theorem~\ref{thm:main} is the K\"ahler version of Demailly--Hacon--P\u{a}un \cite[Conjecture~1.3]{DHP13} and
Fujino--Gongyo \cite[Conjecture~5.8]{FG14} of the pluricanonical extension of dlt pairs.

\begin{theorem}\label{thm:inrto DHP,FG}
Suppose that $K_Y+\Delta_Y$ is nef and that
\[
 K_Y+\Delta_Y\sim_{\mathbb{Q}}D\geq0,\qquad
 T:=\lfloor\Delta_Y\rfloor\subset\operatorname{Supp}D.
\]
Then the restriction map
\[
 H^0\bigl(Y,\mathcal O_Y(m(K_Y+\Delta_Y))\bigr)
 \longrightarrow
 H^0\bigl(T,\mathcal O_Y(m(K_Y+\Delta_Y))|_T\bigr)
\]
is surjective for every integer $m\geq2$ such that
$m(K_Y+\Delta_Y)$ is Cartier.
\end{theorem}

The pluricanonical extension theorem for dlt pairs together with the non-vanishing conjecture implies abundance and the existence of good minimal models, see e.g. \cite{DHP13,FG14,HLL25}.

\vspace{0.2cm}
Theorem~\ref{thm:main} describes the asymptotic behavior of the Lelong numbers of metrics with minimal singularities under small K\"ahler perturbations of a pseudoeffective adjoint class. The key ingredient in the proofs of both dlt extension theorems is Theorem~\ref{thm:zero Lelong on F}, where we show that if $F$ is nef and $F-aS$ is pseudoeffective for some $a>0$, then the metric with minimal singularities on $\OO_X(F)$ has zero Lelong number everywhere.
Once this is established, the proof of Theorem~\ref{thm:dlt}
follows from the argument of Cao--P\u{a}un \cite{CP26},
while the proof of Theorem~\ref{thm:inrto DHP,FG} is completed by the injectivity theorem of Zhou--Zhu \cite{ZZ22}.

\vspace{0.2cm}
We explain the proof of Theorem~\ref{thm:main}.
In our setting, the classes $[\theta_t]$ are merely big
and their volumes may collapse as $t\downarrow0$.
The first key ingredient is the special K\"ahler Fujita approximation
$\pi_j:X_j\to X$ of $[\theta_t]$, whose existence is established by Trusiani \cite[Theorem~B]{Tr}. There exists some $\varphi_j\in\PSH(X,\theta_t)$ satisfying
\[
 \pi_j^*(\theta_t+dd^c\varphi_j)=\beta_j+[F_j],
\]
where $\beta_j$ is a K\"ahler form, $F_j$ is an
effective $\mathbb R$-divisor and $\int_{X_j}\beta_j^n\to \operatorname{vol}([\theta_t])$.
By Tosatti's fundamental orthogonality theorem \cite[Corollaries~1.2, 1.3]{To}, this special K\"ahler Fujita approximation has following important property, see Lemma~\ref{tw:lem:models}.
\begin{equation}\label{intro:error}
     \beta_j^{n-1}\cdot[Q_j]\longrightarrow0,
 \qquad Q_j:=K_{X_j/X}+\lceil F_j\rceil.
\end{equation}
Fix $C>0$. The second key ingredient is a one-parameter family of complex Monge--Amp\`ere equations on each $X_j$:
\[
 \rho_{j,\varepsilon}(c):=
 \frac{\bigl(\beta_j+dd^cU_{j,\varepsilon}(c,\cdot)\bigr)^n}
      {\int_{X_j}\beta_j^n}
 =e^{(1+c)U_{j,\varepsilon}(c,\cdot)-c\Psi_j}\mu_{j,\varepsilon},
 \qquad 0\leq c\leq C,
\]
where $\mu_{j,\varepsilon}$ is a smooth volume form and
$\Psi_j$ is a smooth $\beta_j$-psh function chosen so that the
corresponding potential $\psi_j\in\PSH(X,\theta_t)$ defined by
$\pi_j^*\psi_j=\pi_j^*\varphi_j+\Psi_j$, approximates $V_\theta$ in $L^1(X)$.
At $c=C$, taking the limit in the right-hand side of Monge--Amp\`ere equation we obtain some $u_t\in \PSH(X,\theta_t)$ so that
\begin{equation}\label{eq:exp integration}
    \int_X e^{(1+C)u_t-CV_\theta}\,dV\leq1.
\end{equation}
The crucial point is that, for arbitrary $C>0$, there is a constant $C'$ depending only on $C$ so that
\begin{equation}\label{eq:uniform lower bound}
    u_t\geq (1-r_t)V_{\theta_t}+r_tV_t-C'
\end{equation}
for some $r_t\to0$ as $t\downarrow0$ and some $V_t\in\PSH(X,\theta_t)$ with $\sup_XV_t'=0$.

Let us explain \eqref{eq:uniform lower bound}.
We first establish uniform volume-capacity inequalities in Lemmas~\ref{tw:lem:cap},~\ref{tw:lem:weighted-cap} and derive a uniform lower bound for $U_{j,\varepsilon}-\Psi_j$ even $\operatorname{vol}([\theta_t])$ may collapse.

Set $H_{j,\varepsilon}(c,\cdot):=U_{j,\varepsilon}(c,\cdot)-\Psi_j$.
At $c=0$, it is not hard to prove that for some uniform constant $R>0$,
\[
 \rho_{j,\varepsilon}(0)
 \bigl(\{H_{j,\varepsilon}(0)>R\}\bigr)=o(1)
 \qquad\text{as }t\downarrow0.
\]
The main difficulty is to transport this estimate from $c=0$
to $c=C$.
To this end, we solve $\bar\partial$-equation with an error term as in \cite{Dem16,ZZ16,ZZ20,ZZ22} to construct an ``almost" holomorphic section to approximate smooth section $\chi(H_{j,\varepsilon})s_{Q_j}$ where $s_{Q_j}$ is the canonical section of $\mathcal O_{X_j}(Q_j)$ and $\chi$ is a cut-off function equal to $0$ on $(-\infty,R]$ and equal to $1$ on $[R+1,\infty)$.
This together with \eqref{intro:error} finally transports the estimate at $c=0$ to $c=C\,$:
\[
 \rho_{j,\varepsilon}(C)
 \bigl(\{H_{j,\varepsilon}(C)>R+1\}\bigr)=o(1)
 \qquad\text{as }t\downarrow0.
\]
The central estimates \eqref{eq:exp integration} and \eqref{eq:uniform lower bound} are sufficient to establish \eqref{eq:exp integration conver} and \eqref{eq:Lelong conver}.

\subsection*{Acknowledgements}
This research is supported by the National Key R\&D Program of China
(Grant Nos.~2021YFA1002600 and 2021YFA1003100). Z.~Wang and X.~Zhou
are partially supported by grants from the National Natural Science
Foundation of China (NSFC) (Nos.~12571085 and 12288201), respectively.
L.~Zhu is partially supported by NSFC (No. 12371080).
Z.~Wang is also supported by the Fundamental Research Funds for the Central Universities.

\subsection*{AI Disclosure}
A discussion with AI brought our attention to \cite[Lemma~5.1]{OAI}.

\section{Pseudoeffective adjoint class with a transcendental klt twist}\label{sec:twist}
In this section we prove Theorem~\ref{thm:main}. We fix some notations used throughout this section.
Let $(X,\omega)$ be a compact K\"ahler manifold and let
$\eta$ be a smooth closed real $(1,1)$-form on $X$. Suppose that
\[
 \alpha=c_1(K_X)+[\eta]
\]
is pseudoeffective. We fix a smooth representative $\theta$ of $\alpha$, a smooth metric $e^{-\varphi_{K_X}}$ on $K_X$ so that
\[
 \theta=dd^c\varphi_{K_X}+\eta,\qquad
 dV=e^{\varphi_{K_X}}d\lambda,\qquad \int_XdV=1 .
\]
Set $\theta_t:=\theta+t\omega$ and
\[
 V_\theta:=\sup\{\varphi\in\operatorname{PSH}^-(X,\theta)\},
 \qquad
 V_{\theta_t}:=\sup\{\varphi\in\operatorname{PSH}^-(X,\theta_t)\}.
\]

\begin{theorem}[=Theorem~\ref{thm:main}]\label{tw:thm:end}
Suppose there exists $\varrho\in\PSH(X,\eta)$ such that
\[
 \int_X e^{-\varrho}dV<\infty,\qquad \sup_X\varrho=-1 .
\]
Then for every $m>0$,
\[
 e^{m(V_{\theta_t}-V_\theta)}\longrightarrow1
 \quad  \text{in } L^1(X,e^{-\varrho}dV)
 \quad\text{as }t\downarrow0 .
\]
Moreover,
\[
 \lim_{t\downarrow0}\sup_{x\in X}
 \big|\nu(V_{\theta_t},x)-\nu(V_\theta,x)\big|=0 .
\]
\end{theorem}

\subsection{Special K\"ahler Fujita approximation}
This section should be compared with \cite[Section~4]{LPWZ26}.
Fix \(t>0\) then $[\theta_t]\in H^{1,1} (X,\mathbb R)$ is big. 
Trusiani \cite[Theorem~B]{Tr} proved that every big cohomology class has special K\"ahler Fujita approximations. We first give the precise definition.
\begin{definition}
    Let $\alpha$ be a big cohomology class on compact K\"ahler manifold $X$.
    The data $(\pi_j:X_j\to X,\beta_j,E_j)$ is called a \emph{K\"ahler Fujita Approximation} of $\alpha$ if $\pi_j:X_j\to X$ are modifications of compact K\"ahler manifolds and
\begin{enumerate}
    \item $\pi_j^*\alpha=[\beta_j]+[E_j]$ for some K\"ahler form $\beta_j$ and effective $\mathbb R$-divisor $E_j$ on $X_j$;
    \item $\int_{X_j}\beta_j^n\longrightarrow\operatorname{vol}(\alpha)$.
\end{enumerate}
If further
    $\beta_j^{n-1}\cdot K_{X_j/X}\longrightarrow0$, we say $(\pi_j:X_j\to X,\beta_j,E_j)$ is a \emph{special K\"ahler Fujita approximation}.
\end{definition}
We need the following basic properties of K\"ahler Fujita approximation.
\begin{proposition}[{=\cite[Lemma~3.2, Lemma~3.5]{Tr}}]\label{tw:prop:KFA}
    Let $(\pi_j:X_j\to X,\beta_j,E_j)$ be a K\"ahler Fujita Approximation of $\alpha$ and $\theta$ be a smooth representative of $\alpha$. 
    We shall write $\theta_v=\theta+dd^cv$ for $v\in\PSH(X,\theta)$. Then there exists $\varphi_j\in \operatorname{PSH}(X,\theta)$ such that
    \begin{enumerate}
        \item $\pi_j^*(\theta_{\varphi_j})=\beta_j+[E_j]$;
        \item $\int_X\langle \theta_{\varphi_j}^n\rangle=\int_{X_j}\beta_j^n$;
        \item $\int_X\langle\theta_{\varphi_j}^p\wedge T_1\wedge\cdots\wedge T_{n-p}\rangle\longrightarrow\int_X\langle \theta_{V_\theta}^p\wedge T_1\wedge\cdots\wedge T_{n-p}\rangle$ for any $p=0,\cdots,n$ and closed positive currents $T_1,\cdots,T_{n-p}$ of bidegree $(1,1)$.
    \end{enumerate}
\end{proposition}
Properties $(1)$, $(2)$ are standard, while $(3)$ relies on the recent developments in the theory of complex Monge--Amp\`ere equations with prescribed singularities, see e.g. \cite{DDL18,DDL21a,DDL21b,DDL25}. 

Tosatti \cite{To} proved the \emph{Orthogonality Conjecture}. This fundamental result is crucial to both the existence of special K\"ahler Fujita approximation and proof of Theorem~\ref{tw:thm:end}. 
\begin{theorem}[{\cite[Corollaries~1.2, 1.3]{To}}]\label{tw:thm:orth}
    Let $\alpha$ be a big class on a compact K\"ahler manifold $X$. Then
    \[
    \operatorname{vol}(\alpha)=\langle\alpha^{n-1}\rangle\cdot\alpha.
    \]
    A prime divisor $D$ belongs to the non-K\"ahler locus $E_{\rm nK}(\alpha)$ if and only if 
    \[
    \langle\alpha^{n-1}\rangle\cdot D=0.
    \]
\end{theorem}
Here $\langle\alpha^{p}\rangle$ denotes the movable intersection products of Boucksom \cite{Bou02a,BDPP13}, which can be represented by the non-pluripolar product $\langle \theta_{V_{\theta}}^{p}\rangle$ by \cite{BEGZ10}.

We briefly recall the construction of special K\"ahler Fujita approximation following the line in \cite[Section~4]{Tr}.
First, choose a modification \(p:X_0\to X\) such that the non-K\"ahler locus \(E_{\rm nK}(p^*[\theta_t])\) has divisorial support.
More precisely, there exists \(\psi_0\in\PSH(X_0,p^*\theta_t)\) with
analytic singularities and $\psi\in \PSH(X,\theta_t)$ so that
\[
 \psi_0=p^*\psi,\quad \sup_X\psi=0,\qquad
 p^*(\theta_t+\ddc\psi)
 =p^*\theta_t+\ddc\psi_0=T+\lambda[E].
\]
$E$ is an effective integral divisor so that $\operatorname{Supp}E=E_{\rm nK}(p^*[\theta_t])=p^{-1}E_{\rm nK}([\theta_t])\cup \operatorname{Exc}(p)$, \(\lambda>0\) (depending on $t$) and \(T\) is a K\"ahler current with bounded potentials.

Consider the multiplier ideal sheaf
\[
 \mathfrak a_j:=\mathcal J\!\left(\frac{j}{\lambda}p^*V_{\theta_t}\right).
\]
\cite[Lemma~4.3]{Tr} proved there exists quasi-psh function $\phi_j$ with analytic singularities of type $(\mathfrak a_j,\lambda)$ so that
\[
 \frac{\phi_j}{j}\geq p^*V_{\theta_t}, \qquad p^*\theta_t+dd^c\frac{\phi_j}{j}\geq-\frac{C}{j}\omega_0  \quad\text{on }X_0.
\]
For a sufficiently large integer \(j_0\), we introduce
\[
 \varphi_j':=\frac{\phi_j+j_0\psi_0}{j+j_0}\in\PSH(X_0,p^*\theta_t),
 \qquad \mathcal I_j:=\mathfrak a_j\cdot\OO_{X_0}(-j_0E).
\]
Then $\varphi_j^\prime$ has analytic singularities of type $(\mathcal{J}_j,\frac{\lambda}{j+j_0})$. 
Let \(p_j:X_j\to X_0\) be a log resolution of \(\mathcal I_j\) such that $\operatorname{Supp}(E_j)\cup \operatorname{Exc}(p_j)$ is SNC, where $\mathcal I_j\cdot\OO_{X_j}=\OO_{X_j}(-E_j)$.
We then define
\[
 X_j\xrightarrow{\,p_j\,}X_0\xrightarrow{\,p\,}X,\qquad
 \pi_j:=p\circ p_j.
\]
It follows that
\[
 \begin{aligned}
 \pi_j^*(\theta_t+\ddc\psi)
   &=p_j^*T+\lambda[p_j^*E],\\
 p_j^*(p^*\theta_t+\ddc\varphi_j')
   &=\pi_j^*\theta_t+\ddc(p_j^*\varphi_j')
     =T_j+\frac{\lambda}{j+j_0}[E_j].
 \end{aligned}
\]
Here \(T_j\) is a closed positive current with bounded potentials. Using the Orthogonality Theorem~\ref{tw:thm:orth}, \cite[Section~4]{Tr} proved this nef Fujita approximation is special.

A standard argument modifies nef class to K\"ahler. 
Take \(p_j\)-exceptional
\(\mathbb{R}\)-divisor \(G_j\geq0\) such that \(p_j^*[T]-[G_j]\)
is K\"ahler. Let \(\gamma_j\in p_j^*[T]-[G_j]\) be a K\"ahler form.
There is a function
\(q_j\in\PSH(X,\theta_t)\) satisfying
\[
 \pi_j^*(\theta_t+\ddc q_j)=\gamma_j+[\lambda p_j^*E+G_j],
 \qquad \sup_X q_j=0.
\]
For \(0<a_j<1\) tending to $1$ sufficiently fast, take a K\"ahler
form \(\beta_j\) and an effective \(\mathbb{R}\)-divisor \(F_j\) with
\[
 [\beta_j]=a_j[T_j]+(1-a_j)[\gamma_j],\qquad
 F_j=a_j\Big(\frac{\lambda}{j+j_0}E_j\Big)+(1-a_j)\Big(\lambda p_j^*E+G_j\Big).
\]
Hence there is \(\varphi_j\in\PSH(X,\theta_t)\) satisfying
\[
 \pi_j^*(\theta_t+\ddc\varphi_j)=\beta_j+[F_j],
 \qquad \sup_X\varphi_j=0.
\]
Using the fact that $T_j$ has bounded potentials we see on \(X_j\),
\[
 \pi_j^*\varphi_j
 =a_jp_j^*\varphi_j'+(1-a_j)\pi_j^*q_j+\text{bounded terms}.
\]
The special K\"ahler Fujita approximation satisfies
\[
 \pi_j^* [\theta_t]=[\beta_j]+[F_j],\qquad \int_{X_j}\beta_j^n\to\operatorname{vol}( [\theta_t]).
\]

Write
\[
 \pi_j^*K_X-F_j=K_{X_j}+\sum_i g_{ij}D_{ij},\qquad
 Q_j=\sum_i\max(0,\lceil-g_{ij}\rceil)D_{ij}.
\]
Since $-\sum_i g_{ij}D_{ij}=K_{X_j/X}+F_j$, we have
$g_{ij}\leq0$ and $Q_j=K_{X_j/X}+\lceil F_j\rceil$.
The above special K\"ahler Fujita approximation has following crucial property.

\begin{lemma}\label{tw:lem:models}
It holds that
\begin{equation}\label{tw:e:trace}
  \beta_j^{n-1}\cdot[Q_j]\longrightarrow0.
\end{equation}
For \(v=V_\theta\) and \(v=V_{\theta_t}\) there exist a sequence
\(L_j(v)\in\PSH^-(X,\theta_t)\) such that \(L_j(v)\preccurlyeq\varphi_j\) and
\(L_j(v)\to v\) in \(L^1(X)\). 
Moreover, the envelope of the singularity type $[\varphi_j]$ 
\[
V_j:=P_{\theta_t}[\varphi_j]:=\big(\sup\{\varphi\in \operatorname{PSH}^-(X,\theta_t):\varphi\preccurlyeq\varphi_j\}\big)^*
\]
has same singularity types as $\varphi_j$ and \(V_j\to V_{\theta_t}\) in \(L^1(X)\).
\end{lemma}
Before giving the proof, we explain the roles of $L_j(V_{\theta_t}),L_j(V_\theta)$. 
The aim of introducing $L_j(V_{\theta_t})$
is to deduce $V_j \to V_{\theta_t}$
from $L_j(V_{\theta_t})\leq V_j\leq V_{\theta_t}$.
$L_j(V_\theta)$ will be used later to construct $\theta_t$-psh functions $\psi_j$ with the same singularity types as $\varphi_j$ and satisfying $\psi_j\to V_\theta$ in $L^1(X)$.

\begin{proof}
To prove \eqref{tw:e:trace}, we first establish
\begin{equation}\label{eq:upper bound of Qj}
      Q_j\ \leq\ F_j+2K_{X_j/X}+\sum_{P\subset E_{\rm nK}([\theta_t])}\pi_j^*P.
\end{equation}
By definition, $Q_j=\lceil F_j\rceil+K_{X_j/X}$.
Let $P_0$ be a prime divisor on $X_j$. 
If $P_0$ is $\pi_j$-exceptional or $\operatorname{coeff}_{P_0}F_j=0$, the inequality is trivial.
We only need to deal with the case that $P_0$ is not $\pi_j$-exceptional and $\operatorname{coeff}_{P_0}F_j>0$.
By definition we have 
\[\operatorname{Supp}(F_j)\subset p_j^{-1}(V(\mathfrak{a}_j)\cup E)\cup \operatorname{Exc}(p_j)=p_j^{-1}(E)\cup \operatorname{Exc}(p_j)\subset\pi_j^{-1}\big(E_{\rm nK}([\theta_t])\big)\cup \operatorname{Exc}(\pi_j),
\]
so $P:=\pi_j(P_0)\subset E_{\rm nK}([\theta_t])$ is a prime component. This proves $\operatorname{coeff}_{P_0}Q_j\leq \operatorname{coeff}_{P_0}F_j+\operatorname{coeff}_{P_0}\pi_j^*P$. \eqref{eq:upper bound of Qj} follows as we want.

We prove $\beta_j^{n-1}\cdot [F_j]\to0$.
By Proposition~\ref{tw:prop:KFA} and the orthogonality Theorem~\ref{tw:thm:orth} we get
\begin{align*}
    \beta_j^{n-1}\cdot [F_j]
    =\beta_j^{n-1}\cdot (\pi_j^*\theta_t-\beta_j)
    =&\int_{X_j}\langle(\beta_j+[F_j])^{n-1}\rangle\wedge \pi_j^*\theta_t-\int_{X_j}\beta_j^n\\
    =&\int_X \langle(\theta_{t}+\ddc\varphi_j)^{n-1}\rangle\wedge \theta_t-\int_{X_j}\beta_j^n\\
    \longrightarrow&\int_X\langle(\theta_t+dd^cV_{\theta_t})^{n-1}\rangle\wedge \theta_t -\operatorname{vol}([\theta_t])
    =0.
\end{align*}
By \cite[Lemma~3.4]{Tr}, $\beta_j^{n-1}\cdot K_{X_j/X}\to0$.
For $P\subset E_{\rm nK}([\theta_t])$,
$\langle [\theta_t]^{n-1}\rangle\cdot P=0$ by Theorem~\ref{tw:thm:orth}. Let $\eta_P$ be a smooth representative of $[P]$, we get to know
\[
\begin{aligned}
\beta_j^{n-1}\cdot \pi_j^*P
&=\int_{X_j}\beta_j^{n-1}\wedge \pi_j^*\eta_P
=\int_X\langle(\theta_t+dd^c\varphi_j)^{n-1}\rangle\wedge \eta_P\\
&\longrightarrow \int_X\langle(\theta_t+dd^cV_{\theta_t})^{n-1}\rangle\wedge\eta_P
=\langle[\theta_t]^{n-1}\rangle\cdot P=0.
\end{aligned}
\]

\vspace{0.15cm}
For either \(v=V_\theta\) or \(v=V_{\theta_t}\), we introduce $\theta_t$-psh function
\(\widetilde L_j(v):=(jv+j_0\psi)/(j+j_0)\leq0\). 
On \(X_0\), using \(p^*v\leq p^*V_{\theta_t}\leq\phi_j/j\) we obtain that
\[
 p^*\widetilde L_j(v)
 =\frac{j\,p^*v+j_0\psi_0}{j+j_0}
 \leq\frac{\phi_j+j_0\psi_0}{j+j_0}=\varphi_j'.
\]
We consider
\[
 L_j(v):=a_j\widetilde L_j(v)+(1-a_j)q_j \leq0
\]
and get to know that
\[
 \pi_j^*L_j(v)
 =a_j\pi_j^*\widetilde L_j(v)+(1-a_j)\pi_j^*q_j
 \leq a_jp_j^*\varphi_j'+(1-a_j)\pi_j^*q_j
 =\pi_j^*\varphi_j+\text{bounded terms} .
\]
Thus \(L_j(v)\preccurlyeq\varphi_j\) on \(X\).
Since $q_j$ is uniformly bounded in $L^1(X)$ and $a_j\uparrow1$, we get
\[
 \|L_j(v)-v\|_1
 \leq a_j\frac{j_0}{j+j_0}\|\psi-v\|_1
       +(1-a_j)\|q_j-v\|_1 \longrightarrow0 .
\]

By definition we have $ \varphi_j\leq V_j\leq V_{\theta_t}$ and $L_j(V_{\theta_t})\leq V_j$, hence $V_j\to V_{\theta_t}$ in $L^1(X)$.
For every $\varphi\preccurlyeq\varphi_j, \varphi\in \operatorname{PSH}^-(X,\theta_t)$, it holds that
\[
dd^c(\pi_j^*\varphi-\pi_j^*\varphi_j)=\pi_j^*(\theta_t+dd^c\varphi)-\pi_j^*(\theta_t+dd^c\varphi_j)
\geq -\beta_j-[F_j].
\]
Thus $\pi_j^*\varphi-\pi_j^*\varphi_j$ is $\beta_j$-psh and bounded from above on $X_j\backslash F_j$. 
It extends to a $\beta_j$-psh function denoted by $\Phi_0$.
Since $\varphi\leq0$ we get $\Phi_0\leq-\pi_j^*\varphi_j$, in particular $\int_{X_j}\Phi_0\, \beta_j^n\leq-\int_{X_j}\pi_j^*\varphi_j\,\beta_j^n$ which is independent of the choice of $\varphi$. So we get $\sup_{X_j}\Phi_0\leq  C_j$ for some $C_j$ and $\varphi\leq\varphi_j+C_j$ follows easily. 
The proof is complete.
\end{proof}

\subsection{A one-parameter family of Monge--Amp\`ere equations}
For every $0<t<1$ and integer \(k\geq1\) we can choose $\pi_j:X_j\to X$ for some \(j=j(t,k)\) so large that
\begin{equation}\label{tw:e:choice}
 (k+1)\frac{\beta_j^{n-1}\cdot[Q_j]}{\int_{X_j}\beta_j^n}\leq t,\qquad
 \|L_j(V_\theta)-V_\theta\|_{L^1(X)}+\|V_j-V_{\theta_t}\|_{L^1(X)}
      \leq\min(t,1/k).
\end{equation}
First, using $L_j(V_\theta)\to V_\theta$ we construct $\theta_t$-psh $\psi_j\sim V_j$ so that $\psi_j\to V_\theta$ in $L^1(X)$.

As in the proof of Lemma~\ref{tw:lem:models},
$
 \pi_j^*\!\left(\max\{L_j(V_\theta),V_j-k\}\right)-\pi_j^*\varphi_j
$
extends to a bounded
\(\beta_j\)-psh function $\Psi$ on \(X_j\).  
Since $\beta_j$ is K\"ahler, by e.g. \cite[Theorem~1]{BK07}, there are smooth $\Psi_{j,\ell}\in \PSH(X_j,\beta_j)$, $\Psi_{j,\ell}\downarrow \Psi$.
We can choose a sufficiently late term \(\Psi_j:=\Psi_{j,\ell(j)}\) and define a function $\psi_j\in\PSH(X,\theta_t)$ by
\[
 \pi_j^*\psi_j=\pi_j^*\varphi_j+\Psi_j.
\]
By enlarging $\ell(j)$ we may further assume that
\[
 \begin{aligned}
  &\max\{L_j(V_\theta),V_j-k\}
  \leq\psi_j\leq V_j+\min(t,1/k),\\
  &\left\|\psi_j-\max\{L_j(V_\theta),V_j-k\}\right\|_{L^1(X)}
  \leq\min(t,1/k).
 \end{aligned}
\]
Using $\psi_j\geq L_j(V_\theta)$ and \eqref{tw:e:choice}, we obtain
\(\|(V_\theta-\psi_j)_+\|_1\leq\min(t,1/k)\). Moreover, we obtain the desired $L^1$ convergence: for every $t>0$ being fixed,
\begin{align*}
     \|\psi_j-V_\theta\|_1
 &\leq \|\psi_j-\max\{L_j(V_\theta),V_j-k\}\|_1
    + \|\max\{L_j(V_\theta),V_j-k\}-V_\theta\|_1\\
   & \leq \min\{t,1/k\}+\|L_j(V_\theta)-V_\theta\|_1+\|(V_j-k-V_\theta)_+\|_1\\
   & \leq
 2\min(t,1/k)+\|(-k-V_\theta)_+\|_1\longrightarrow0,\qquad k\to\infty ,
\end{align*}
where the second inequality is because $|\max\{L_j(V_\theta),V_j-k\}-V_\theta|\leq |\max\{L_j(V_\theta),V_j-k\}-\max\{V_\theta,V_j-k\}|+|\max\{V_\theta,V_j-k\}-V_\theta|\leq |L_j(V_\theta)-V_\theta|+|(V_j-k-V_\theta)_+|$.

\vspace{0.2cm}
\smallskip\noindent\emph{Monge--Amp\`ere equations on \(X_j\).}
Recall $\pi_j^*K_X-F_j=K_{X_j}+\sum_i g_{ij}D_{ij}$.
Let $e^{-\varphi_{F_j}},e^{-\varphi_{D_{ij}}}$ be the canonical metric of $F_j,D_{ij}$ respectively.
We construct smooth metrics $e^{-\varphi_{D_{ij},\varepsilon}}$ on $D_{ij}$ as follows.
Let $e^{-\varphi_{ij}^0}$ be a smooth metric on $D_{ij}$ and $f_{ij}$ be a local defining function of $D_{ij}$, we then define
\[
\varphi_{D_{ij},\varepsilon}:=\log\Big(|f_{ij}|^2+\varepsilon e^{\varphi^0_{ij}}\Big)
\]
which is a smooth and satisfies
\[
 \varphi_{D_{ij},\varepsilon}\downarrow\varphi_{D_{ij}},\qquad
 dd^c\varphi_{D_{ij},\varepsilon}\geq-\frac{A_j\,\varepsilon}{\varepsilon+|f_{ij}|^2e^{-\varphi^0_{ij}}}\beta_j.
\]
$A_j$ is a constant may depend on $j$.

If we put
\[
 \ell_j:=\pi_j^*(\varphi_{K_X}+\varphi_j)-\varphi_{F_j}
\]
then by $\pi_j^*(dd^c\varphi_{K_X}+\eta+t\omega+dd^c\varphi_j)=\pi_j^*(\theta_t+dd^c\varphi_j)=\beta_j+[F_j]$ we get
\begin{equation}\label{tw:e:ell}
 dd^c\ell_j=\beta_j-\pi_j^*(\eta+t\omega).
\end{equation}
In particular, $e^{-\ell_j}$ is a smooth metric on $\pi_j^*K_X-F_j=K_{X_j}+\sum g_{ij}D_{ij}$. 
Moreover
\begin{equation}\label{eq:muj}
    \mu_j:=\pi_j^*(e^{\varphi_j}dV)=e^{\ell_j-\sum g_{ij}\varphi_{D_{ij}}}\,d\lambda
\end{equation}
and we set
\[
\mu_{j,\varepsilon}
       :=e^{\ell_j-\sum_i g_{ij}\varphi_{D_{ij},\varepsilon}}d\lambda .
\]
Since $g_{ij}\leq0$, we see $\mu_{j,\varepsilon}\downarrow\mu_j$ as $\varepsilon\to0$.

We fix a constant $C>0$ from now on.
For $c\in[0,C]$ we solve the Monge--Amp\`ere equation
\begin{equation}\label{tw:e:ma}
 \rho_{j,\varepsilon}(c)
 :=\frac{\bigl(\beta_j+dd^cU_{j,\varepsilon}(c,\cdot)\bigr)^n}{\int_{X_j}\beta_j^n}
 =e^{(1+c)U_{j,\varepsilon}(c,\cdot)-c\Psi_j}\mu_{j,\varepsilon},
 \qquad (\beta_j)_{U_{j,\varepsilon}}(c):=\beta_j+dd^cU_{j,\varepsilon}(c,\cdot)>0 ,
\end{equation}
then $U_{j,\varepsilon}(c,\cdot)$ is a smooth function on $[0,C]\times X_j$. We will often omit \(c\) from the notation.
We introduce
\[
H_{j,\varepsilon}:=U_{j,\varepsilon}-\Psi_j.
\]

\smallskip\noindent\emph{Monge--Amp\`ere equations descending on \(X\).}
The bounded solution $U_{j,\varepsilon}$ corresponds to a function \(u_{j,\varepsilon}\in\PSH(X,\theta_t)\) in the following way
\[
 \pi_j^*u_{j,\varepsilon}=\pi_j^*\varphi_j+U_{j,\varepsilon}.
\]
Then $u_{j,\varepsilon}\sim \varphi_j$ and
\[
 H_{j,\varepsilon}=\pi_j^*(u_{j,\varepsilon}-\psi_j) .
\]
For simplicity, we will write
\[
 \mathcal M_j(v):=
 \frac{\langle(\theta_t+dd^cv)^n\rangle}{\int_{X_j}\beta_j^n},\qquad v\in\PSH(X,\theta_t).
\]
For $v\sim\varphi_j$, $\mathcal M_j(v)$ is a probability measure.
We define the function $b_{j,\varepsilon}$ by
\[
 \pi_j^*b_{j,\varepsilon}
 =\exp\!\left(\sum_i g_{ij}(\varphi_{D_{ij}}-\varphi_{D_{ij},\varepsilon})\right)
 =\frac{d\mu_{j,\varepsilon}}{d\mu_j}.
\]
Then Monge--Amp\`ere equation \eqref{tw:e:ma} descends on $X$:
\begin{equation}\label{tw:e:base}
 \mathcal M_j(u_{j,\varepsilon})
 =e^{(1+c)u_{j,\varepsilon}-c\psi_j}b_{j,\varepsilon}\,dV .
\end{equation}
Note that $u_{j,\varepsilon}$ does not have full Monge--Amp\`ere mass in general, while $\operatorname{vol}([\theta_t])\geq\int_X\langle (\theta_t+dd^cu_{j,\varepsilon})^n\rangle=\int_{X_j}\beta_j^n\to\operatorname{vol}([\theta_t])$ as $j\to\infty$.

\vspace{0.15cm}
For a Borel set \(K\subset X\), we introduce the normalized relative capacity
\[
 \operatorname{Cap}_j(K)
 :=\frac{1}{\int_{X_j}\beta_j^n}
   \sup\Big\{
   \int_K\big\langle(\theta_t+\ddc \varphi)^n\big\rangle: \varphi\in\PSH(X,\theta_t),\, V_j-1\leq \varphi\leq V_j\Big\} .
\]
The following volume-capacity inequality is very useful, see e.g. \cite[Section~2]{LWZ24}, \cite[Lemma~3.9]{DDL21a}.
\begin{lemma}\label{tw:lem:cap}
There are constant \(b,C_1>0\) independent of $(t,k,j)$ such that
\[
 dV(K)\le C_1\exp(-b\,\operatorname{Cap}_j(K)^{-1/n})
\]
for every Borel set \(K\subset X\).
\end{lemma}
\begin{proof}
We only need to prove the inequality for compact non-pluripolar $K\subset X\backslash A_j$, where $\pi_j^{-1}(A_j)\supset F_j\cup \operatorname{Exc}(\pi_j)$. The following extremal function is standard.
\[
P_{K,j}:=\Big(\sup\big\{\varphi\in\PSH(X,\theta_t):\varphi\leq0\text{ on }K,\varphi\preccurlyeq\varphi_j\big\}\Big)^*
\]
Since $K$ is non-pluripolar we get $P_{K,j}$ is $\theta_t$-psh and $\varphi_j\leq P_{K,j}\leq \varphi_j+C_j$ for some constant $C_j$. Indeed $\varphi_j\leq P_{K,j}$ is trivial. If we set $m_j:=\sup_XP_{K,j}$, then for any candidate $\varphi$ for $P_{K,j}$, $\varphi-m_j$ is a candidate for $V_j$ so $\varphi-m_j\leq V_j$ and $P_{K,j}-m_j\leq V_j$ follows.
By Lemma~\ref{tw:lem:models} $V_j$ has the same singularity type as $\varphi_j$, so we get $P_{K,j}\leq \varphi_j+C_j$.

Since $\varphi_j$ is locally bounded on $X\backslash A_j$, a balayage method shows that $\langle(\theta_t+dd^cP_{K,j})^n\rangle$ puts no mass on $X\backslash K$.
Hence $\int_{X_j}\beta_j^n=\int_X\langle(\theta_t+dd^c\varphi_j)^n\rangle=\int_X\langle(\theta_t+dd^cP_{K,j})^n\rangle=\int_K\langle(\theta_t+dd^cP_{K,j})^n\rangle$.
Let $m_j:=\sup_XP_{K,j}$, then $V_j\leq P_{K,j}\leq V_j+m_j$.
We consider
\[
\varphi:=(1-\frac{1}{M_j})V_j+\frac{1}{M_j}(P_{K,j}-m_j),\qquad M_j:=\max\{m_j,1\},
\]
then $\varphi$ is a candidate of $\operatorname{Cap}_j$ and it follows that 
\[
\operatorname{Cap}_j(K)\geq\frac{1}{\int_{X_j}\beta_j^n}\int_K\langle(\theta_t+dd^c\varphi)^n\rangle\geq \frac{1}{M_j^n\int_{X_j}\beta_j^n}\int_K\langle(\theta_t+dd^cP_{K,j})^n\rangle=\frac{1}{M_j^n}.
\]
It is well-known that there are constants $a_0,C_0$ so that
\begin{align*}
    \int_Xe^{-a_0(\varphi-\sup_X\varphi)}dV\leq C_0,\qquad\varphi\in\PSH(X,\theta_t).
\end{align*}
Since $P_{K,j}\leq0$ a.e. on $K$, we get to know that $dV(K)\leq C_0e^{-a_0m_j}$.
The conclusion then follows from $\operatorname{Cap}_j(K)^{-1/n}\leq 1+m_j$.
\end{proof}
Put
\[
 d\nu_{j,\varepsilon}:=e^{V_j}b_{j,\varepsilon}\,dV .
\]
We also need a weighted volume-capacity inequality.

\begin{lemma}\label{tw:lem:weighted-cap}
Let $0<\gamma<1/n$, there is a constant $C_\gamma>0$ so that
for every \(t,k,j\) there exists \(0<\varepsilon_0(t,k,j)\leq\min(t,1/k)\) satisfying
if \(0<\varepsilon\leq\varepsilon_0(t,k,j)\) then
\begin{equation}\label{tw:e:weighted-small}
 \nu_{j,\varepsilon}(K)\leq dV(K)+\min(t,1/k)\exp\!\left(-\operatorname{Cap}_j(K)^{-\gamma}\right) \leq
 C_\gamma\exp\,\!\bigl(-\operatorname{Cap}_j(K)^{-\gamma}\bigr)
\end{equation}
for all Borel sets \(K\subset X\). 
\end{lemma}

\begin{proof}
In Lemma~\ref{tw:lem:models} we proved that $V_j\geq\varphi_j$ has the same singularity type as $\varphi_j$,
this together with $\pi_j^*(\theta_t+dd^c\varphi_j)=\beta_j+[F_j]$ implies \(\pi_j^*V_j-\pi_j^*\varphi_j\) corresponds to a bounded \(\beta_j\)-psh function \(\Phi_j\) on \(X_j\).
By definition
\(\mu_j=e^{\pi_j^*\varphi_j}\pi_j^*dV\) we get
\[
\pi_j^*\big(e^{V_j}(b_{j,\varepsilon}-1)dV\big)
=e^{\Phi_j}(d\mu_{j,\varepsilon}-d\mu_j).
\]
Write $\pi_j^*dV=J_jdv_j$ where $dv_j:=\beta_j^n$. Then $J_j^{1-p_j}\in L^1(X_j,dv_j)$ for $p_j>1$ sufficiently close to $1$.
So we get
\[
\begin{aligned}
\int_X e^{p_jV_j}|b_{j,\varepsilon}-1|^{p_j}\,dV
=\int_{X_j}e^{p_j\Phi_j}
\left|\frac{d\mu_{j,\varepsilon}-d\mu_j}{dv_j}\right|^{p_j}
J_j^{1-p_j}dv_j.
\end{aligned}
\]
Since $\mu_{j,\varepsilon}\downarrow\mu_j$ as $\varepsilon\downarrow0$, we get to know the right-hand side tends to $0$ as $\varepsilon\downarrow0$.
Lemma~\ref{tw:lem:cap} implies that
 \[
\begin{aligned}
&\int_K e^{V_j}|b_{j,\varepsilon}-1|\,dV\\
&\leq
\left\|e^{V_j}(b_{j,\varepsilon}-1)\right\|_{L^{p_j}(X,dV)}
dV(K)^{1-\frac{1}{p_j}}\\
&\leq C_1^{1-\frac{1}{p_j}}
\left\|e^{V_j}(b_{j,\varepsilon}-1)\right\|_{L^{p_j}(X,dV)}\exp\left(
-b\left(1-\frac{1}{p_j}\right)
\operatorname{Cap}_j(K)^{-1/n}
\right).
\end{aligned}
\]
Since $0<\gamma<1/n$, we can choose $\varepsilon_0(t,k,j)$ so that if $\varepsilon\leq\varepsilon_0$ then
\begin{equation}\label{tw:e:weighted-approx}
 \int_K e^{V_j}|b_{j,\varepsilon}-1|\,dV
 \leq\min(t,1/k)\exp\!\left(-\operatorname{Cap}_j(K)^{-\gamma}\right).
 \end{equation}

We then infer that $\nu_{j,\varepsilon}(K)=\int_Ke^{V_j}(b_{j,\varepsilon}-1)\,dV+\int_K e^{V_j}dV\leq \min\{t,1/k\} \exp\!\left(-\operatorname{Cap}_j(K)^{-\gamma}\right)+ V(K)$.
Finally, using $0<\gamma<1/n$ again, Lemma~\ref{tw:lem:cap} proves the second inequality.
The proof is complete.
\end{proof}

\vspace{0.15cm}
\subsection{Proof of Theorem~\ref{thm:main}.}
\begin{proof}
Take
\(B_0\) such that \(\theta_t\leq B_0\omega\) for \(0<t\leq1\), then for some $a_0,A_0>0$,
\begin{equation}\label{tw:e:skoda}
 \int_X e^{-a_0(w-\sup_X w)}dV\leq A_0,\qquad \sup_Xw\leq\int_Xw\,dV+A_0,\qquad \forall \, w\in\PSH(X,\theta_t).
\end{equation}
Since \(b_{j,\varepsilon}\geq1\), $\psi_j\leq V_j+\min\{t,1/k\}$, 
equation \eqref{tw:e:base} and Jensen's inequality give us
\begin{align*}
    (1+c)\int_X u_{j,\varepsilon}\,dV
 &\leq c\int_X\psi_j\,dV
     +\log\int_X e^{(1+c)u_{j,\varepsilon}-c\psi_j}\,dV\\
 &\leq c\min\{t,1/k\}+\log \int_X e^{(1+c)u_{j,\varepsilon}-c\psi_j}b_{j,\varepsilon}\,dV \leq C.
\end{align*}
Thus \eqref{tw:e:skoda} gives
\(\sup_Xu_{j,\varepsilon}\leq C_2\).
Since $u_{j,\varepsilon}\sim\varphi_j$, we get \(u_{j,\varepsilon}-\sup_Xu_{j,\varepsilon}\leq V_j\). As a conclusion,
\begin{equation}\label{tw:e:upper}
 \begin{gathered}
  u_{j,\varepsilon}\leq V_j+C_2\leq V_{\theta_t}+C_2,\qquad
  V_j-k\leq\psi_j\leq V_j+\min(t,1/k),\\
  \|(V_\theta-\psi_j)_+\|_{L^1(X)}\leq\min(t,1/k).
 \end{gathered}
\end{equation}

\smallskip\noindent\emph{The first $L^\infty$ estimate of $u_{j,\varepsilon}$.}
The following capacity method is standard in the $L^\infty$ estimate of Monge--Amp\`ere equation, see e.g. \cite[Section~3.4]{LWZ24}.
We pick some \(r\in(C/(1+C),1)\), and put
\[
 V_*:=r\psi_j+(1-r)V_j,\qquad
 A_l:=\{u_{j,\varepsilon}<V_*-l\},\quad l\geq0 .
\]
Let \(\varphi\) be a candidate of \(\operatorname{Cap}_j\) and \(0<a\leq1-r\),
set
\[
 v_a:=r\psi_j+(1-r-a)V_j+a\varphi,\qquad
 B_l:=\{u_{j,\varepsilon}<v_a-l\}.
\]
Since \(V_j-1\leq \varphi\leq V_j\), we have \(V_*-a\leq v_a\leq V_*\)
and \(A_{l+a}\subset B_l\subset A_l\).

Using \(0<(1+c)r-c\leq r\) and \eqref{tw:e:upper}, we obtain that on \(A_l\)
\begin{align*}
 (1+c)u_{j,\varepsilon}-c\psi_j
 &\leq (1+c)V_*-c\psi_j-(1+c)l\\
 &= ((1+c)r-c)\psi_j+(1+c)(1-r)V_j-(1+c)l\\
 &\leq ((1+c)r-c)(V_j+1)+(1+c)(1-r)V_j-(1+c)l\\
 &=V_j+(1+c)r-c-(1+c)l\leq V_j+r-l.
\end{align*}
This implies that $\mathcal M_j(u_{j,\varepsilon})=e^{(1+c)u_{j,\varepsilon}-c\psi_j-V_j}\nu_{j,\varepsilon}\leq e^{r-l}\nu_{j,\varepsilon}$ on $A_l$. 
Since $v_a\sim u_{j,\varepsilon}$, comparison principle \cite[Corollary~3.6]{DDL18} gives us 
\begin{align*}
 a^n\int_{A_{l+a}}\mathcal M_j(\varphi)
 &\leq\int_{B_l}\mathcal M_j(v_a)
 \leq\int_{B_l}\mathcal M_j(u_{j,\varepsilon})\\
 &\leq e^{r-l}\nu_{j,\varepsilon}(A_l).
\end{align*}
Since $\varphi$ is arbitray, we obtain
\begin{equation}\label{tw:e:first-cap}
 a^n\operatorname{Cap}_j(A_{l+a})
 \leq e^{r-l}\nu_{j,\varepsilon}(A_l).
\end{equation}

Put \(g_{t,k,j,\varepsilon}(l):=\operatorname{Cap}_j(A_l)^{1/n}\),
which is decreasing in $l$ and $0\leq g_{t,k,j,\varepsilon}\leq1$.
Taking
\(a=1-r\) in \eqref{tw:e:first-cap}, volume-capacity estimate \eqref{tw:e:weighted-small} then gives us
\[
 (1-r)g_{t,k,j,\varepsilon}(l+1-r)\leq e^{(r-l)/n}\big(dV(X)+\min\{t,1/k\}\big)^{1/n}\leq e^{(r-l)/n}2^{1/n}.
\]
In particular we obtain
\[
\lim_{l\to+\infty}\sup_{t,k,j,\varepsilon}g_{t,k,j,\varepsilon}(l)=0.
\]
On the other hand, \eqref{tw:e:first-cap} and \eqref{tw:e:weighted-small} imply that
\[
 a\,g(l+a)\leq (e^r C_\gamma)^{1/n}
       \exp\!\left(-\frac{1}{n\,g(l)^{n\gamma}}\right),
 \qquad 0<a\leq1-r .
\]
An iteration argument due to di Giorgi (we refer readers to e.g. \cite[Lemma~5.4]{Ko17}) yields that for some $C_4>0$ independent of $(t,k,j,\varepsilon)$, $g(C_4)=0$. This implies that
\begin{equation}\label{tw:e:first-lower}
 u_{j,\varepsilon}\geq r\psi_j+(1-r)V_j-C_4 .
\end{equation}
The constant $r\in(C/(C+1),1)$ is closed to $1$ when $C$ is large, which is inconvenient when taking the limit. We will prove that the coefficient of $V_j$ can be chosen arbitrarily close to $1$ if $t$ is sufficiently small. 

\vspace{0.1cm}
\smallskip\noindent\emph{A uniform estimate of $H_{j,\varepsilon}$, $|\sup_X u_{j,\varepsilon}|$ and a shell with small mass.}
\eqref{tw:e:upper} and
\eqref{tw:e:first-lower} imply that
\[
 -(1-r)\min(t,1/k)-C_4
 \leq u_{j,\varepsilon}-\psi_j\leq k+C_2 \qquad \text{on }X.
\]
It follows that
\begin{align*}
    \sup_X u_{j,\varepsilon}
 \geq\int_X u_{j,\varepsilon}\,dV
 &\geq\int_X\psi_j\,dV-(1-r)-C_4\\
 &\geq\int_X V_\theta\,dV-\|(V_\theta-\psi_j)_+\|_1-(1-r)-C_4\\
 &\geq\int_X V_\theta\,dV-\min(t,1/k)-(1-r)-C_4 .
\end{align*}
On $X_j$, $H_{j,\varepsilon}
 :=U_{j,\varepsilon}-\Psi_{j}=\pi_j^*(u_{j,\varepsilon}-\psi_j)$ and hence
\[
 -(1-r)\min(t,1/k)-C_4
 \leq H_{j,\varepsilon}\leq k+C_2 .
\]
We can take a uniform constant \(C_6\geq C_2\) independent of $(t,k,j,\varepsilon)$ such that
\begin{equation}\label{tw:e:H}
 -C_6\leq H_{j,\varepsilon}\leq k+C_6,\qquad
 |\sup_X u_{j,\varepsilon}|\leq C_6 .
\end{equation}
The envelope functions \(V_{\theta_t}\) decrease to \(V_\theta\) as
\(t\downarrow0\). 
By \eqref{tw:e:upper} we obtain that
\begin{align*}
 \int_X(u_{j,\varepsilon}-\psi_j-C_6)_+\,dV
 \leq\int_X(V_{\theta_t}+C_2-\psi_j-C_6)_+\,dV
 &\leq\int_X(V_{\theta_t}-V_\theta)\,dV+
             \|(V_\theta-\psi_j)_+\|_1\\
 &\leq\|V_{\theta_t}-V_\theta\|_1+t=:\delta_t .
\end{align*}
Set \(R:=C_6+3\). It follows that
\begin{equation}\label{tw:e:shell}
 \begin{aligned}
 dV\{u_{j,\varepsilon}-\psi_j>R-2\}&\leq\delta_t,\\
 \nu_{j,\varepsilon}\{u_{j,\varepsilon}-\psi_j>R-2\}&\leq\delta_t+t, 
 \end{aligned}
\end{equation}
where the second inequality uses volume-capacity estimate \eqref{tw:e:weighted-small}.

On \(X_j\) we set
\[
 \mathcal S_{j,\varepsilon}:=\{R\leq H_{j,\varepsilon}\leq R+1\}.
\]
On \(X\) we can rewrite \eqref{tw:e:base} as
\[
 (\pi_j)_*\rho_{j,\varepsilon}
 =e^{u_{j,\varepsilon}-V_j+c(u_{j,\varepsilon}-\psi_j)}
       \nu_{j,\varepsilon}.
\]
Since \(\rho_{j,\varepsilon}\) gives no mass to \(\operatorname{Supp}F_j\),
\eqref{tw:e:upper} and \(C_2\leq C_6\) give
\begin{equation}\label{eq:shell of positive c}
\begin{aligned}
    \rho_{j,\varepsilon}(\mathcal S_{j,\varepsilon})
 &=\int_{\{R\leq u_{j,\varepsilon}-\psi_j\leq R+1\}}e^{u_{j,\varepsilon}+c(u_{j,\varepsilon}-\psi_j)}b_{j,\varepsilon}\,dV \\
 &=\int_{\{R\leq u_{j,\varepsilon}-\psi_j\leq R+1\}}e^{u_{j,\varepsilon}-V_j+c(u_{j,\varepsilon}-\psi_j)}\,d\nu_{j,\varepsilon}\\
 &\leq e^{C_6+C(R+1)}
       \nu_{j,\varepsilon}\{u_{j,\varepsilon}-\psi_j>R-2\}
       \leq e^{C_6+C(R+1)}(\delta_t+t).
\end{aligned}
\end{equation}
If $c=0$, we see $\rho_{j,\varepsilon}(0)=e^{U_{j,\varepsilon}}\mu_{j,\varepsilon}$.
This yields a better estimate
\begin{equation}\label{eq:shell of c=0}
\begin{aligned}
   \rho_{j,\varepsilon}(0)\{H_{j,\varepsilon}(0)>R-2\}
 &=\int_{\{u_{j,\varepsilon}(0)-\psi_j>R-2\}}e^{u_{j,\varepsilon}-V_j}\,\nu_{j,\varepsilon}\\
 &\leq e^{C_6}\nu_{j,\varepsilon}\{u_{j,\varepsilon}(0)-\psi_j>R-2\}\leq e^{C_6}(\delta_t+t).
\end{aligned}
\end{equation}

The following two functions will occur in the \(L^2\)
estimate. The first is a smooth nondecreasing function \(0\leq\chi\leq1\),
$\chi=0$ on \((-\infty,R]\) and $\chi=1$ on \([R+1,\infty)\). The second is a
smooth convex function \(f\) with
\begin{equation}\label{tw:e:convex-weight}
 C+2\leq f'\leq C+3,\qquad \min_{[-R-1,-R]}f''>0.
\end{equation} 
By \cite[Theorem~3.2]{DP04}, for each \(t>0\) we can take a nonpositive quasi-psh function \(\varrho_t\) with analytic singularities such that
\begin{equation}\label{tw:e:twist-reg}
 \eta+dd^c\varrho_t\geq-t\omega,\qquad \varrho_t\geq\varrho .
\end{equation}
By Guan--Zhou's strong openness theorem \cite{GZ15},
\(e^{-\varrho}\in L^p(X,dV)\) for some \(p>1\).

Since \(\mu_j=e^{\pi_j^*\varphi_j}\pi_j^*dV\) and $U_{j,\varepsilon}+\pi_j^*\varphi_j=\pi_j^*u_{j,\varepsilon}$, we introduce
\begin{align*}
 S_{j,\varepsilon}(c)
 &:=\int_{\mathcal S_{j,\varepsilon}}
    e^{U_{j,\varepsilon}-f(-H_{j,\varepsilon})-\pi_j^*\varrho_t}\mu_j\\
 &=\int_{\mathcal S_{j,\varepsilon}}
   e^{\pi_j^*u_{j,\varepsilon}
      -f(\pi_j^*\psi_j-\pi_j^*u_{j,\varepsilon})-\pi_j^*\varrho_t}\pi_j^*dV\\
 &=\int_{\{R\leq u_{j,\varepsilon}-\psi_j\leq R+1\}}
   e^{u_{j,\varepsilon}-f(\psi_j-u_{j,\varepsilon})-\varrho_t}dV\\
 &\leq e^{C_6}\big(\sup_{[-R-1,-R]}e^{-f}\big)\, 
 \int_{\{u_{j,\varepsilon}-\psi_j>R-2\}}e^{-\varrho}dV\\
 &\leq e^{C_6}\big(\sup_{[-R-1,-R]}e^{-f}\big)\,\|e^{-\varrho}\|_{L^p(dV)}\,
       dV\{u_{j,\varepsilon}-\psi_j>R-2\}^{1-1/p}.
\end{align*}
Thus \eqref{eq:shell of positive c} and \eqref{eq:shell of c=0} give us
\begin{equation}\label{tw:e:smooth-shell}
 \begin{aligned}
 \rho_{j,\varepsilon}(\mathcal S_{j,\varepsilon})
       +S_{j,\varepsilon}(c)&\lesssim\delta_t^{\,1-1/p}+t,\\
 \rho_{j,\varepsilon}(0)\{H_{j,\varepsilon}(0)>R-2\}
       &\lesssim\delta_t+t.
 \end{aligned}
\end{equation}
Here and below, the implicit constant in $\lesssim$ is independent of $(t,k,j,\varepsilon)$.
In particular, these three terms tend to $0$ as \(t\downarrow0\),
uniformly for $k\geq1$, $j=j(t,k)$, $0<\varepsilon\leq\varepsilon_0(t,k,j)$
and $0\leq c\leq C$.

\vspace{0.1cm}
\smallskip\noindent\emph{The gradient estimate of $U_{j,\varepsilon}$.}
Set \(h:=-\partial_c U_{j,\varepsilon}\) and \(\Delta_{j,\varepsilon}:=\operatorname{tr}_{(\beta_j)_{U_{j,\varepsilon}}}dd^c\).
In this part we use the maximum principle to derive bounds for $h$ and $\Delta_{j,\varepsilon}h$.

Differente both sides of Monge--Amp\`ere equation \eqref{tw:e:ma} with respect to \(c\) gives
\[
\partial_c\rho_{j,\varepsilon}=\partial_ce^{(1+c)U_{j,\varepsilon}-c\Psi_j}\mu_{j,\varepsilon}=(U_{j,\varepsilon}+(1+c)\partial_cU_{j,\varepsilon}-\Psi_j)\rho_{j,\varepsilon}
=(H_{j,\varepsilon}-(1+c)h)\rho_{j,\varepsilon},
\]
and
\[
\partial_c\rho_{j,\varepsilon}=\frac{n dd^c(\partial_cU_{j,\varepsilon})\wedge(\beta_j+dd^cU_{j,\varepsilon})^{n-1}}{\int_{X_j}\beta_j^n}
=-(\Delta_{j,\varepsilon}h)\frac{(\beta_j+dd^cU_{j,\varepsilon})^{n}}{\int_{X_j}\beta_j^n}=-(\Delta_{j,\varepsilon}h)\rho_{j,\varepsilon}.
\]
As a conclusion,
\begin{equation}\label{tw:e:linearized-ma}
 \partial_c\rho_{j,\varepsilon}
  =\bigl(H_{j,\varepsilon}-(1+c)h\bigr)\rho_{j,\varepsilon}
  =-(\Delta_{j,\varepsilon}h)\rho_{j,\varepsilon}.
\end{equation}
At a minimum of \(h\), $\Delta_{j,\varepsilon}h\geq0$ hence we get \((1+c)h\geq H_{j,\varepsilon}\geq-C_6\) by \eqref{tw:e:H}. Thus $-C_6/(1+c)$ is the lower bound of $h$.

Since \(\beta_j+dd^c\Psi_j\geq0\), $H_{j,\varepsilon}=U_{j,\varepsilon}-\Psi_j$, we have
\(dd^cH_{j,\varepsilon}\leq(\beta_j)_{U_{j,\varepsilon}}\).
Therefore \(\Delta_{j,\varepsilon}H_{j,\varepsilon}=\operatorname{tr}_{(\beta_j)_{U_{j,\varepsilon}}}dd^cH_{j,\varepsilon}\leq n\).
This together with \eqref{tw:e:linearized-ma} gives us
\[
 \Delta_{j,\varepsilon}\bigl((1+c)h-H_{j,\varepsilon}\bigr)
 =(1+c)\bigl((1+c)h-H_{j,\varepsilon}\bigr)-\Delta_{j,\varepsilon}H_{j,\varepsilon}
 \geq(1+c)\bigl((1+c)h-H_{j,\varepsilon}\bigr)-n .
\]
At a maximum of $(1+c)h-H_{j,\varepsilon}$, we get 
\[(1+c)h-H_{j,\varepsilon}\leq \frac{n}{1+c}+\frac{1}{1+c}\Delta_{j,\varepsilon}((1+c)h-H_{j,\varepsilon})\leq \frac{n}{1+c}.
\]
By \eqref{tw:e:linearized-ma}, $\Delta_{j,\varepsilon}h=(1+c)h-H_{j,\varepsilon}$. So we obtain the upper bound for $\Delta_{j,\varepsilon}h=(1+c)h-H_{j,\varepsilon}$.
We can conclude that
\begin{equation}\label{tw:e:linearized-bounds}
 \begin{gathered}
  -C_6\leq (1+c)h,\qquad (1+c)h\leq H_{j,\varepsilon}+\frac{n}{1+c},\\
   (1+c)h\leq k+C_6+n,\qquad
  \frac{|\partial_c\rho_{j,\varepsilon}|}{\rho_{j,\varepsilon}}=|H_{j,\varepsilon}-(1+c)h|
  \le (H_{j,\varepsilon})_++n+C_6.
 \end{gathered}
\end{equation}
The third inequality uses \eqref{tw:e:H}.

An integration by parts yields that
\begin{equation}\label{tw:e:gradient}
 \frac{1}{2\pi}\int_{X_j} e^{-h}|\partial h|^2_{(\beta_j)_{U_{j,\varepsilon}}}
                     \rho_{j,\varepsilon}
 =\int_{X_j}e^{-h}\Delta_{j,\varepsilon}h\,\rho_{j,\varepsilon}
 \leq n e^{C_6},
\end{equation}
where the inequality uses $h\geq-C_6$ and $\Delta_{j,\varepsilon}h\leq n/(1+c)\leq n$.

We introduce a positive \((n-1,n-1)\)-form \(G\) 
\begin{equation}\label{tw:e:G}
 G:=n(h+C_*)\,\frac{((\beta_j)_{U_{j,\varepsilon}})^{n-1}}
                         {\int_{X_j}\beta_j^n},\qquad C_*=C_6+1.
\end{equation}
$G$ satisfies following useful equation by \eqref{tw:e:linearized-ma}:
\[
dd^cG=ndd^ch\wedge \frac{(\beta_j+dd^cU_{j,\varepsilon})^{n-1}}{\int_{X_j}\beta_j^n}
=(\Delta_{j,\varepsilon}h)\rho_{j,\varepsilon}=-\partial_c\rho_{j,\varepsilon}.
\]

\smallskip\noindent\emph{Two error terms associated with \(Q_j\).}
The regularized metric on $Q_j$ has local weight
\[
 \varphi_{Q_j,\varepsilon}:=\sum_i\tilde{g}_{ij} \varphi_{D_{ij},\varepsilon},
 \qquad \tilde{g}_{ij}=\max(0,\lceil-g_{ij}\rceil),
\]
and let \(s_{Q_j}\) denote the canonical section of \(\OO(Q_j)\).
In this step we control the error terms
\begin{align*}
 I_{j,\varepsilon}(c)
 &:=\sup_{X_j}(h+C_*)\int_{X_j}
     |\Delta_{j,\varepsilon}\varphi_{Q_j,\varepsilon}|\,\rho_{j,\varepsilon},\\
 J_{j,\varepsilon}(c)
 &:=\int_{X_j}\bigl(1-|s_{Q_j}|^2 e^{-\varphi_{Q_j,\varepsilon}}\bigr)
                       |\partial_c\rho_{j,\varepsilon}|.
\end{align*}
We show that
\begin{align}
 \limsup_{\varepsilon\downarrow0}\sup_{c\in[0,C]} I_{j,\varepsilon}(c)
       &\lesssim t,\label{tw:e:trace-error}\\
 \lim_{\varepsilon\downarrow0}\sup_{c\in[0,C]} J_{j,\varepsilon}(c)
       &=0.\label{tw:e:section-error}
\end{align}
We first notive that
\begin{align*}
 \int_{X_j}\Delta_{j,\varepsilon}\varphi_{Q_j,\varepsilon}\,
                 \rho_{j,\varepsilon}
 &=\frac{n\int_{X_j}dd^c\varphi_{Q_j,\varepsilon}\wedge
                 ((\beta_j)_{U_{j,\varepsilon}})^{n-1}}
              {\int_{X_j}\beta_j^n}\\
  &=n\,\frac{[\beta_j]^{n-1}\cdot[Q_j]}{\int_{X_j}\beta_j^n}.
\end{align*}
Using
\eqref{tw:e:choice} and \eqref{tw:e:linearized-bounds} we get
\[
\sup_{X_j}(h+C_*)\int_{X_j}\Delta_{j,\varepsilon}\varphi_{Q_j,\varepsilon}\,
                 \rho_{j,\varepsilon}
\leq n(k+C_6+C_*+n)\frac{t}{k+1}.
\]
We only need to control
$\sup_{c\in[0,C]}\int_{X_j}(-\Delta_{j,\varepsilon}\varphi_{D_{ij},\varepsilon})_+
                          \rho_{j,\varepsilon}$.
Recall that the curvature of metric $e^{-\varphi_{D_{ij},\varepsilon}}$ satisfies
\[
 dd^c \varphi_{D_{ij},\varepsilon}
 \geq -A_j\,\frac{\varepsilon}{|s_i|_{0}^2+\varepsilon}\,\beta_j
 \qquad\text{on }X_j,
\]
where $|s_i|^2_0$ is the norm of the canonical section $s_i$ of $\OO(D_{ij})$ with respect to a fixed smooth metric $e^{-\varphi_{ij}^0}$.
The idea is dividing $X_j=\big\{|s_i|_0^2\leq\sqrt{\varepsilon}\big\}\cup\big\{|s_i|_0^2>\sqrt{\varepsilon}\big\}$, the small tube converge to $D_{ij}$ hence can have arbitrarily small Monge--Amp\`ere capacity, while on its complement, $\varepsilon/(|s_i|_0^2+\varepsilon)\le\sqrt{\varepsilon}$ is also small. 

By \eqref{tw:e:H} we have
\[
 \|U_{j,\varepsilon}\|_{L^\infty(X_j)}
 \leq \|\Psi_j\|_{L^\infty(X_j)}+k+C_6=:C_{jk}.
\]
It is well-known that for every Borel set \(K'\subset X_j\), there is a pure dimensional constant $C_n$ such that
\begin{align*}
     &\frac{\displaystyle\int_{K'}\beta_j\wedge
             \bigl(\beta_j+dd^c U_{j,\varepsilon}\bigr)^{n-1}}
      {\displaystyle\int_{X_j}\beta_j^n}
 \leq C_n C_{jk}^{n-1}\,
       \operatorname{Cap}_{\beta_j}^{0}(K'),\\
     &\operatorname{Cap}_{\beta_j}^0(K'):=\frac{1}{\int_{X_j}\beta^n_j}\sup\Big\{
     \int_{K'}(\beta_j+dd^c\varphi')^n:-1\leq\varphi'\leq0,\,\varphi'\in\PSH(X_j,\beta_j)\Big\}.
\end{align*}
Since \(D_{ij}\) is pluripolar, we have
\[
 \operatorname{Cap}_{\beta_j}^{0}
       \bigl(\{|s_i|_0^2\leq\sqrt{\varepsilon}\}\bigr)
 \longrightarrow 0\qquad\text{as }\varepsilon\downarrow0.
\]
On the other hand, 
\[
\frac{\varepsilon}{|s_i|_0^2+\varepsilon}\leq\sqrt{\varepsilon}\qquad\text{on } \{|s_i|_0^2>\sqrt{\varepsilon}\},
\]
so we obtain
\[
 \sup_c\int_{X_j}(-\Delta_{j,\varepsilon}\varphi_{D_{ij},\varepsilon})_+
                          \rho_{j,\varepsilon}
 \leq nA_j\left(
  C_n C_{jk}^{n-1}\,
   \operatorname{Cap}_{\beta_j}^{0}
      \bigl(\{|s_i|_0^2\leq\sqrt{\varepsilon}\}\bigr)
   +\sqrt{\varepsilon}\right)
 \longrightarrow 0\qquad \text{as }\varepsilon\downarrow0.
\]
\eqref{tw:e:trace-error} is therefore proved.

\eqref{tw:e:section-error} is even easier, we observe that
\[
 |s_{Q_j}|^2 e^{-\varphi_{Q_j,\varepsilon}}
 =\prod_{i:\tilde{g}_{ij}>0}
      \left(\frac{|s_i|_0^2}{|s_i|_0^2+\varepsilon}\right)^{\tilde{g}_{ij}}
 \longrightarrow1\quad\text{almost everywhere}.
\]
Recall that $|\partial_c\rho_{j,\varepsilon}|/\rho_{j,\varepsilon}=|H_{j,\varepsilon}-(1+c)h|$ and $\rho_{j,\varepsilon}=e^{U_{j,\varepsilon}+cH_{j,\varepsilon}}\mu_{j,\varepsilon}$ by
\eqref{tw:e:ma},  \eqref{tw:e:linearized-bounds}, so we get
\(|\partial_c\rho_{j,\varepsilon}|\leq C_{t,k,j}\mu_{j,\varepsilon}\).
Since \(\mu_{j,\varepsilon}\leq\mu_{j,1}\) is a smooth volume form, dominated convergence theorem leads us to \eqref{tw:e:section-error}.

By \eqref{tw:e:trace-error} and \eqref{tw:e:section-error}, we can choose a sufficiently small
\(\varepsilon_0(t,k,j)\) so that
\begin{equation}\label{tw:e:divisor-errors}
 \sup_{0\leq c\leq C}
 \bigl(I_{j,\varepsilon}(c)+J_{j,\varepsilon}(c)\bigr)
 \lesssim t
 \qquad \forall\,0<\varepsilon\leq\varepsilon_0(t,k,j).
\end{equation}

\smallskip\noindent\emph{A weight function $W$.}
In \eqref{tw:e:convex-weight} we introduced a smooth convex function $f$ on $\mathbb R$, now we define
\[
 W:=e^{-f(-H_{j,\varepsilon})-cH_{j,\varepsilon}} .
\]
We claim that
\begin{equation}\label{tw:e:domination}
 1+C_*+(H_{j,\varepsilon})_+^2+h+e^h\lesssim W .
\end{equation}
 By \eqref{tw:e:linearized-bounds} we get $h\leq \frac{H_{j,\varepsilon}}{1+c}+n$.
 If $H_{j,\varepsilon}\leq0$ then the left-hand side is bounded from above by $1+C_*+n+e^{n}$, while the right-hand side is bounded from below by $\inf_{x\in[0,C_6]}e^{-f(x)}$, since \(H_{j,\varepsilon}\geq-C_6\). \eqref{tw:e:domination} is proved.
 If \(H_{j,\varepsilon}\geq0\), we use $f'\geq C+2$ to get $-f(-H_{j,\varepsilon})\geq-f(0)+(C+2)H_{j,\varepsilon}$.
 Hence $W\geq e^{-f(0)+2H_{j,\varepsilon}}$ and \eqref{tw:e:domination} follows from $1+x+x^2+e^{x}\lesssim e^{2x}$.

\vspace{0.1cm}
\smallskip\noindent\emph{$\bar\partial$-equation with an error term and almost holomorphic approximation of smooth section $\chi(H_{j,\varepsilon})s_{Q_j}$.}
Recall that $\chi$ is a smooth cut-off function with $\chi=0$ on $(-\infty,R]$ and $\chi=1$ on $[R+1,+\infty)$,
in this step we construct a $L^2$ section $w$ of $\OO(Q_j)$ with small $\|\bar\partial w\|_{L^2}$, $\|w-\chi(H_{j,\varepsilon})s_{Q_j}\|_{L^2}$. The technique is solving $\bar\partial$-equation with an error term, see e.g. \cite{Dem16,ZZ16,ZZ20,ZZ22}.
Let \(Z_t\subset X\) be an analytic set such that \(\varrho_t\) is smooth on \(X\setminus Z_t\). We set
\[
 X_j^\circ:=X_j\setminus\left(\bigcup_i D_{ij}\cup\pi_j^{-1}(Z_t)\right).
\]
On \(X_j^\circ\), the line bundle \(-K_{X_j}+Q_j\) is equipped with the smooth metric $e^{-\Phi}$, where
\[
 \Phi:=-\ell_j-U_{j,\varepsilon}
       +\sum_\ell (g_{\ell j}+\tilde{g_{\ell j}})\varphi_{D_{\ell j}}
       +\pi_j^*\varrho_t+f(-H_{j,\varepsilon}).
\]
In fact, we have introduced $\ell_j:=\pi_j^*(\varphi_{K_X}+\varphi_j)-\varphi_{F_j}$, which is a smooth metric on $\pi_j^*K_X-F_j=K_{X_j}+\sum g_{ij}D_{ij}$ satisfying $dd^c\ell_j=\beta_j-\pi_j^*(\eta+t\omega)$ by \eqref{tw:e:ell}.
It follows that
\begin{align*}
 i\partial\bar\partial\Phi
 &=2\pi\bigl(-(\beta_j)_{U_{j,\varepsilon}}
        +\pi_j^*(\eta+t\omega+dd^c\varrho_t)
        -f'(-H_{j,\varepsilon})dd^cH_{j,\varepsilon}\bigr)\\
 &\quad+f''(-H_{j,\varepsilon})i\partial H_{j,\varepsilon}
                                  \wedge\bar\partial H_{j,\varepsilon}\\
 &\geq -2\pi\bigl(1+f'(-H_{j,\varepsilon})\bigl)(\beta_j)_{U_{j,\varepsilon}}+f''(-H_{j,\varepsilon})i\partial H_{j,\varepsilon}
                                  \wedge\bar\partial H_{j,\varepsilon}\\                            
 &\geq-d(\beta_j)_{U_{j,\varepsilon}}
        +f''(-H_{j,\varepsilon})i\partial H_{j,\varepsilon}
                                  \wedge\bar\partial H_{j,\varepsilon},\qquad d:=2\pi(C+4),
\end{align*}
where we use \(\eta+t\omega+dd^c\varrho_t\geq0\), \(dd^cH_{j,\varepsilon}\leq(\beta_j)_{U_{j,\varepsilon}}\) and $f'\leq C+3$.
The curvature has a negative term $-d(\beta_j)_{U_{j,\varepsilon}}$, which leads to a $\bar\partial$-equation with error term.

We set
\[
 g:=\bar\partial\bigl(s_{Q_j}\chi(H_{j,\varepsilon})\bigr)
   =s_{Q_j}\chi'(H_{j,\varepsilon})\bar\partial H_{j,\varepsilon}.
\]
Choose a complete K\"ahler metric \(\Omega\) on \(X_j^\circ\) and for each \(\kappa>0\) we define
\[
 \Omega_\kappa:=(\beta_j)_{U_{j,\varepsilon}}+\kappa\Omega .
\]
We identify \(Q_j\)-valued $(0,q)$-forms with \((-K_{X_j}+Q_j)\)-valued
\((n,q)\)-forms, then 
\begin{align*}
 |s_{Q_j}|^2 e^{-\Phi}\,dV_{\Omega_\kappa}
 &=|f_j|^2e^{-\Phi}d\lambda\\
 &=|f_j|^2e^{\ell_j+U_{j,\varepsilon}-\sum (g_{ij}+\tilde{g}_{ij})\varphi_{D_{ij}}-\pi_j^*\varrho_t-f(-H_{j,\varepsilon})}\,d\lambda\\
 &=e^{U_{j,\varepsilon}-f(-H_{j,\varepsilon})-\pi_j^*\varrho_t}\,\,e^{\ell_j-\sum g_{ij}\varphi_{D_{ij}}}\,d\lambda\\
& =e^{U_{j,\varepsilon}-f(-H_{j,\varepsilon})-\pi_j^*\varrho_t}\,\,\mu_j 
\end{align*}
where $f_j$ is the local defining function of $s_{Q_j}$ so that $|f_j|^2=e^{\sum \tilde g_{ij}\varphi_{D_{ij}}}$, and \eqref{eq:muj} gives the last equality.
We then observe that
\[
 \int_{X_j} e^{U_{j,\varepsilon}-f(-H_{j,\varepsilon})-\pi_j^*\varrho_t}\mu_j
 =\int_X e^{u_{j,\varepsilon}-f(\psi_j-u_{j,\varepsilon})-\varrho_t}dV
 \leq e^{C_6-\min_{[-k-C_6,C_6]}f}\int_X e^{-\varrho}dV<+\infty .
\]
Moreover,
 $|\bar\partial H_{j,\varepsilon}|_{\Omega_\kappa}
 \leq |\bar\partial H_{j,\varepsilon}|_{(\beta_j)_{U_{j,\varepsilon}}}$ which is bounded on \(X_j\). Hence for fixed $\kappa$,
\begin{center}
\(\displaystyle
 \bar\partial H_{j,\varepsilon}\wedge\,\colon
 L^2_{n,0}\longrightarrow L^2_{n,1}
 \quad\text{is a bounded linear operator},
\)
\end{center}
where we abbreviate $L^2_{n,q}(X^\circ_j,-K_{X_j}+Q_j,e^{-\Phi},\Omega_\kappa)$ to $L^2_{n,q}$.
This in particular implies \(g=\bar\partial\bigl(\chi(H_{j,\varepsilon})s_{Q_j}\bigr)=\bar\partial H_{j,\varepsilon}\wedge \chi'(H_{j,\varepsilon})s_{Q_j}\in \operatorname{ker}\bar\partial\subset L^2_{n,1}\).

\vspace{0.1cm}
Take \(\zeta\in\operatorname{Dom}\bar\partial^*
\cap\ker\bar\partial\) of bidegree \((n,1)\),
Bochner--Kodaira--Nakano inequality implies that
\begin{equation}\label{eq:BKN}
    \int_{X_j^\circ} f''(-H_{j,\varepsilon})
  |(\bar\partial H_{j,\varepsilon}\wedge)^*\zeta|^2
        e^{-\Phi}dV_{\Omega_\kappa}
 \leq\|\bar\partial^*\zeta\|^2+d\|\zeta\|^2 .
\end{equation}
In fact, for smooth compactly supported $(-K_{X_j}+Q_j)$-valued $(n,1)$-form $\zeta$ we obtain that,
\begin{align*}
 &\|\bar\partial\zeta\|^2+\|\bar\partial^*\zeta\|^2\\
 &\quad\geq
 \int_{X_j^\circ}
 \big\langle
 [i\partial\bar\partial\Phi,\Lambda_{\Omega_\kappa}]
 \zeta,\zeta
 \big\rangle_{\Omega_\kappa}
 \,e^{-\Phi}\,dV_{\Omega_\kappa}\\
 &\quad\geq
 -d\int_{X_j^\circ}
 \big\langle
 [L_{\Omega_\kappa},\Lambda_{\Omega_\kappa}]
 \zeta,\zeta
 \big\rangle_{\Omega_\kappa}
 \,e^{-\Phi}\,dV_{\Omega_\kappa}\\
 &\qquad\quad
 +\int_{X_j^\circ}f''(-H_{j,\varepsilon})
 \big\langle
 [i\partial H_{j,\varepsilon}\wedge\bar\partial H_{j,\varepsilon},
 \Lambda_{\Omega_\kappa}]\zeta,\zeta
 \big\rangle_{\Omega_\kappa}
 \,e^{-\Phi}\,dV_{\Omega_\kappa}\\
 &\quad=
 -d\|\zeta\|^2
 +\int_{X_j^\circ}f''(-H_{j,\varepsilon})
 \big|(\bar\partial H_{j,\varepsilon}\wedge)^*\zeta\big|_{\Omega_\kappa}^2
 e^{-\Phi}\,dV_{\Omega_\kappa},
\end{align*}
the last equality uses point-wise equality $[L,\Lambda]\zeta=\zeta$ and $\langle[\sqrt{-1}\partial H_{j,\varepsilon}
\wedge\bar\partial H_{j,\varepsilon},
\Lambda_{\Omega_\kappa}]\zeta,\zeta
 \rangle_{\Omega_\kappa}=
|(\bar\partial H_{j,\varepsilon}\wedge)^*
\zeta|_{\Omega_\kappa}^2$ for $(n,1)$-form $\zeta$. \eqref{eq:BKN} follows since $(X_j^\circ,\Omega_\kappa)$ is complete.

We then obtain 
\begin{align*}
    |\langle g,\zeta\rangle|^2
 &=|\langle \bar\partial H_{j,\varepsilon}\wedge \chi'(H_{j,\varepsilon})s_{Q_j},\zeta\rangle|^2\\
 &=|\langle \chi'(H_{j,\varepsilon})s_{Q_j},(\bar\partial H_{j,\varepsilon}\wedge )^*\zeta\,\rangle|^2\\
 &\leq
 \Big(\int_{X_j^\circ\cap\mathcal{S}_{j,\varepsilon}}\frac{\chi'(H_{j,\varepsilon})^2}{f''(-H_{j,\varepsilon})} |s_{Q_j}|^2e^{-\Phi}\, dV_{\Omega_\kappa}\Big)
 \Big(\int_{X_j^\circ\cap\mathcal{S}_{j,\varepsilon}}f''(-H_{j,\varepsilon})|\bar\partial H_{j,\varepsilon}\wedge )^*\zeta|^2e^{-\Phi}\,dV_{\Omega_\kappa}\Big)\\
 &\leq  \Big(\sup_{x\in[R,R+1]}\frac{\chi'(x)^2}{f''(-x)}\Big) \cdot S_{j,\varepsilon}(c)
       \bigl(\|\bar\partial^*\zeta\|^2+d\|\zeta\|^2\bigr),
\end{align*}
where we use the fact that $\chi'(H_{j,\varepsilon})$ is supported on $\mathcal{S}_{j,\varepsilon}:=\{R\leq H_{j,\varepsilon}\leq R+1\}$ and $S_{j,\varepsilon}(c):=\int_{\mathcal{S}_{j,\varepsilon}}e^{U_{j,\varepsilon}-f(-H_{j,\varepsilon})-\pi_j^*\varrho_t}\,\mu_j$.
This means the conjugate linear operator
\begin{align*}
   L^2_{n,0}\oplus L^2_{n,1}\supset \{(\bar\partial^*\zeta,\sqrt d\zeta):\zeta\in\operatorname{Dom}\bar\partial^*
\cap\ker\bar\partial\}&\longrightarrow\mathbb{C},\\
   (\bar\partial^*\zeta,\sqrt d\zeta)&\longmapsto \langle g,\zeta\rangle
\end{align*}
is bounded.
By Hahn--Banach extension and Riesz
representation theorem there exist
\((\sigma_\kappa,\tau_\kappa)\in  L^2_{n,0}\oplus L^2_{n,1}\) satisfying
\[
 \langle g,\zeta\rangle
 =\langle\sigma_\kappa,\bar\partial^*\zeta\rangle
        +\sqrt d\,\langle\tau_\kappa,\zeta\rangle,\qquad
 \|\sigma_\kappa\|^2+\|\tau_\kappa\|^2\lesssim S_{j,\varepsilon}(c),\qquad \forall\,\zeta\in \operatorname{Dom}\bar\partial^*
\cap\ker\bar\partial.
\]
We may assume \(\tau_\kappa\in\ker\bar\partial\).
Moreover, for any $\zeta\in\operatorname{Dom}\bar\partial^*$, we decompose $\zeta=\zeta_0+\zeta^\perp$ so that $\zeta_0\in\operatorname{ker}\bar\partial$ and $\zeta^\perp\in(\operatorname{ker}\bar\partial)^\perp$.
Since $\bigl(\operatorname{ker}(\bar\partial: L^2_{n,1}\to L^2_{n,2})\bigr)^\perp\subset\operatorname{ker}(\bar\partial^*:L^2_{n,1}\to L^2_{n,0})$, we see $\bar\partial^*\zeta^\perp=0$, which implies $\bar\partial^*\zeta=\bar\partial^*\zeta_0$
and in particular $\langle\sigma_\kappa,\bar\partial^*\zeta\rangle=\langle\sigma_\kappa,\bar\partial^*\zeta_0\rangle$.
Since $g,\tau_\kappa\in\operatorname{ker}\bar\partial$ we get $\langle g-\sqrt d\tau_\kappa,\zeta\rangle=\langle g-\sqrt d\tau_\kappa,\zeta_0\rangle$.
As a result, 
\[
\langle g,\zeta\rangle
 =\langle\sigma_\kappa,\bar\partial^*\zeta\rangle
        +\sqrt d\,\langle\tau_\kappa,\zeta\rangle,\qquad 
        \forall\,\zeta\in\operatorname{Dom}\bar\partial^*,
\]
since $(\bar\partial^*)^*=\bar\partial$, we get $\sigma_\kappa\in\operatorname{Dom}\bar\partial$ and
\[
 \bar\partial\sigma_\kappa+\sqrt d\,\tau_\kappa=g.
\]

Note that the norm on $L^2_{n,0}(X_j^\circ,e^{-\Phi},\Omega_\kappa)$ is independent of $\kappa$ and the norms on $L^2_{n,1}(X_j^\circ,e^{-\Phi},\Omega_\kappa)$ are equivalent for all $\kappa$ and $\|\cdot\|_{\kappa}\leq\|\cdot\|_{\kappa'}$ if $\kappa\geq\kappa'$.
Therefore for every fixed $\kappa_0$, $\{(\sigma_{\kappa},\tau_\kappa):\kappa\leq\kappa_0\}$ are uniformly bounded in $L^2_{n,0}\oplus L^2_{n,1}(\Omega_{\kappa_0})$.
Then there is a subsequence $\kappa_m\downarrow0$ satisfying, for every $\kappa_0>0$ it holds that
\[
 (\sigma_{\kappa_m},\tau_{\kappa_m})
 \rightharpoonup(\sigma,\tau)
 \quad\text{weakly in } L^2_{n,0}\oplus L^2_{n,1}(\Omega_{\kappa_0}).
\]
By lower semicontinuity of weak convergence we get
\begin{align*}
 \|\sigma\|^2+\|\tau\|_{\Omega_{\kappa_0}}^2
 &\leq\liminf_{m\to\infty}
  \left(\|\sigma_{\kappa_m}\|^2+
        \|\tau_{\kappa_m}\|_{\Omega_{\kappa_0}}^2\right)\\
 &\leq\liminf_{m\to\infty}
  \left(\|\sigma_{\kappa_m}\|^2+
        \|\tau_{\kappa_m}\|_{\Omega_{\kappa_m}}^2\right)
 \lesssim S_{j,\varepsilon}(c).
\end{align*}
Letting \(\kappa_0\downarrow0\), monotone convergence theorem yields that
\begin{equation}\label{eq:limit L2}
 \|\sigma\|^2+\|\tau\|_{(\beta_j)_{U_{j,\varepsilon}}}^2
 \lesssim S_{j,\varepsilon}(c).
\end{equation}
It is easy to see that \(\bar\partial\sigma+\sqrt d\,\tau=g\) in the sense of distributions on $X_j^\circ$. 
We set
\(w:=s_{Q_j}\chi(H_{j,\varepsilon})-\sigma\), this equation is equivalent to \(\bar\partial w=\sqrt d\,\tau\).

Recall that $W:=e^{-f(-H_{j,\varepsilon})-cH_{j,\varepsilon}}$, so $W\rho_{j,\varepsilon}=e^{U_{j,\varepsilon}-f(-H_{j,\varepsilon})}\mu_{j,\varepsilon}$.
Since $\mu_{j,\varepsilon}=e^{\ell_j-\sum g_{ij}\varphi_{D_{ij},\varepsilon}}d\lambda$,
we obtain that
\begin{center}
\(\displaystyle
 \frac{e^{-\Phi}d\lambda}
      {e^{-\varphi_{Q_j,\varepsilon}}W\rho_{j,\varepsilon}}
 =e^{-\pi_j^*\varrho_t}\exp\!\left(
   \sum_i\bigl(g_{ij}+\tilde{g_{ij}}\bigr)
   (\varphi_{D_{ij},\varepsilon}-\varphi_{D_{ij}})
 \right)\geq1.
\)
\end{center}
Hence
\begin{equation}\label{tw:e:cutoff-bound}
\begin{aligned}
 \int_{X_j^\circ}\!
  \left(|\sigma|^2+
     |\bar\partial w|^2_{(\beta_j)_{U_{j,\varepsilon}}}\right)
   e^{-\varphi_{Q_j,\varepsilon}}W\,\rho_{j,\varepsilon}
   &\leq \int_{X_j^\circ}\!
  \left(|\sigma|^2+
     |\bar\partial w|^2_{(\beta_j)_{U_{j,\varepsilon}}}\right) e^{-\Phi}\,d\lambda\\
     &=\|\sigma\|^2+d\|\tau\|^2_{(\beta_j)_{U_{j,\varepsilon}}}
 \lesssim S_{j,\varepsilon}(c).
 \end{aligned}
\end{equation}
Since $X_j\backslash X_j^\circ$ is an analytic set, $L^2$ estimate \eqref{tw:e:cutoff-bound} then implies that
\(\bar\partial w=\sqrt d\,\tau\) extends to the whole \(X_j\) in the sense of distributions by \cite{Dem82}.
Elliptic regularity for \(\bar\partial\) operator further gives us
\(w\in W^{1,2}(X_j,Q_j)\).

\vspace{0.1cm}
\smallskip\noindent\emph{Transport the estimate from \(c=0\) to \(c=C\).}
We have proved
\[
\rho_{j,\varepsilon}(0)\{H_{j,\varepsilon}(0)>R-2\}
\lesssim \delta_t^{1-1/p}+t,
\]
now we can prove the central estimate mentioned in the introduction
\[
\rho_{j,\varepsilon}(C)\{H_{j,\varepsilon}(C)>R+1\}
\lesssim (\delta_t^{1-1/p}+t)^{1/2}.
\]
Let
\(\chi_1(x):=\log(1+\chi(x)^2)/\log 2\). Since
\(\partial_c H_{j,\varepsilon}=-h\), we obtain that
\begingroup
\makeatletter\@fleqnfalse\makeatother
\begin{equation}\label{tw:e:transport-derivative}
 \begin{aligned}
 \frac{d}{dc}\int_{X_j}\chi_1(H_{j,\varepsilon})\,\rho_{j,\varepsilon}
 &=\int_{X_j}\chi_1(H_{j,\varepsilon})\,\partial_c\rho_{j,\varepsilon}\\
 &\quad-\int_{X_j}\chi_1'(H_{j,\varepsilon})h\,\rho_{j,\varepsilon}.
 \end{aligned}
\end{equation}
\endgroup
For the second term in \eqref{tw:e:transport-derivative}, we use $h\geq-C_6$ and \eqref{tw:e:smooth-shell} to obtain 
\begin{equation}\label{eq:second term}
 \begin{aligned}
 -\int_{X_j}\chi_1'(H_{j,\varepsilon})h\,\rho_{j,\varepsilon}
 =-\int_{\mathcal{S}_{j,\varepsilon}}\chi_1^\prime(H_{j,\varepsilon})h\,\rho_{j,\varepsilon}
 &\leq C_6\|\chi_1'\|_\infty\,
            \rho_{j,\varepsilon}(\mathcal S_{j,\varepsilon})\\
 &\lesssim\delta_t^{\,1-1/p}+t.
 \end{aligned}
\end{equation}
It remains to bound the first term in \eqref{tw:e:transport-derivative}
from above. 
We write 
\begin{align*}
    \int_{X_j}(\log2)\chi_1(H_{j,\varepsilon})\partial_c\rho_{j,\varepsilon}
&=\int_{X_j}\bigl((\log 2)\chi_1(H_{j,\varepsilon})
      -\log(1+|s_{Q_j}|^2 e^{-\varphi_{Q_j,\varepsilon}}
              \chi(H_{j,\varepsilon})^2)\bigr)
                    \partial_c\rho_{j,\varepsilon}\\
&+\int_{X_j}  \bigl(\log(1+|s_{Q_j}|^2 e^{-\varphi_{Q_j,\varepsilon}}
                  \chi(H_{j,\varepsilon})^2)-\log (1+|w|^2e^{-\varphi_{Q_{j,\varepsilon}}})\bigr)
                     \partial_c\rho_{j,\varepsilon}\\
 &+\int_{X_j}  \log (1+|w|^2e^{-\varphi_{Q_{j,\varepsilon}}})
                     \partial_c\rho_{j,\varepsilon}.                  
\end{align*}
For the first term, using
\(0\leq\log(1+y)-\log(1+xy)\leq1-x\), $\forall\, 0\leq x,y\leq1$, we get
\begin{center}
\(\displaystyle
 \begin{aligned}
 &\left|\int_{X_j}\bigl((\log 2)\chi_1(H_{j,\varepsilon})
      -\log(1+|s_{Q_j}|^2 e^{-\varphi_{Q_j,\varepsilon}}
              \chi(H_{j,\varepsilon})^2)\bigr)
                    \partial_c\rho_{j,\varepsilon}\right|\\
 &\qquad=\left|\int_{X_j}\bigl(\log(1+\chi(H_{j,\varepsilon})^2)-\log(1+|s_{Q_j}|^2 e^{-\varphi_{Q_j,\varepsilon}}
              \chi(H_{j,\varepsilon})^2)\bigr)
                    \partial_c\rho_{j,\varepsilon}\right|\\                   
 &\qquad\leq\int_{X_j}
   (1-|s_{Q_j}|^2 e^{-\varphi_{Q_j,\varepsilon}})
                 |\partial_c\rho_{j,\varepsilon}|
       =:J_{j,\varepsilon}(c).
 \end{aligned}
\)
\end{center}
We have already proved $\sup_{c\in[0,C]}J_{j,\varepsilon}(c)\lesssim t$ in \eqref{tw:e:divisor-errors}.

For the second term, recall that $w:=s_{Q_j}\chi(H_{j,\varepsilon})-\sigma$.
Using $\log(1+a|x|^2)-\log(1+a|x-y|^2)\leq \sqrt{a}|y|$, $\forall a\geq0,x,y\in\mathbb{C}$, we get
\begin{center}
\(\displaystyle
 \begin{aligned}
 &\left|\int_{X_j}
   \bigl(\log(1+|s_{Q_j}|^2 e^{-\varphi_{Q_j,\varepsilon}}
                  \chi(H_{j,\varepsilon})^2)-\log (1+|w|^2e^{-\varphi_{Q_{j,\varepsilon}}})\bigr)
                     \partial_c\rho_{j,\varepsilon}\right|\\
 &\quad\leq\int_{X_j}|\sigma|e^{-\varphi_{Q_j,\varepsilon}/2}
                          |\partial_c\rho_{j,\varepsilon}|\\
 &\quad\lesssim\int_{X_j}|\sigma|e^{-\varphi_{Q_j,\varepsilon}/2}
             (1+(H_{j,\varepsilon})_+)\rho_{j,\varepsilon}\\
 &\quad\leq
    \left(\int_{X_j}|\sigma|^2e^{-\varphi_{Q_j,\varepsilon}}
                         W\,\rho_{j,\varepsilon}\right)^{1/2}
    \left(\int_{X_j}\frac{(1+(H_{j,\varepsilon})_+)^2}{W}
                         \rho_{j,\varepsilon}\right)^{1/2}\\
 &\quad\lesssim S_{j,\varepsilon}(c)^{1/2}
 \end{aligned}
\)
\end{center}
where $|\partial_c\rho_{j,\varepsilon}|\leq ((H_{j,\varepsilon})_++n+C_6)\,\rho_{j,\varepsilon}$ is proved in \eqref{tw:e:linearized-bounds},
$1+(H_{j,\varepsilon})^2_+\lesssim W$ is proved in
\eqref{tw:e:domination} and $\int_{X_j}|\sigma|^2e^{-\varphi_{Q_j},\varepsilon}W\rho_{j,\varepsilon
}\lesssim S_{j,\varepsilon
}(c)$ is proved in \eqref{tw:e:cutoff-bound}.

It remains to estimate $\int_{X_j}\log(1+|w|^2e^{-\varphi_{Q_j,\varepsilon}})\,\partial_c\rho_{j,\varepsilon}$.
We first carry out the calculations for
\(w\in C^\infty(X_j,Q_j)\). We set
\begin{align*}
 v:=1+|w|^2e^{-\varphi_{Q_j,\varepsilon}},\qquad
 A:=\frac{\langle\bar\partial w,w\rangle_{\varphi_{Q_j,\varepsilon}}}{v},\\
 \mathcal D(w):=\int_{X_j}
 |\bar\partial w|^2_{(\beta_j)_{U_{j,\varepsilon}}}
 e^{-\varphi_{Q_j,\varepsilon}}W\,\rho_{j,\varepsilon}.
\end{align*}
Recall that the positive $(n-1,n-1)$-form $G$ satisfies 
\[
G=n(h+C_*)\frac{((\beta_j)_{U_{j,\varepsilon}})^{n-1}}{\int_{X_j}\beta_j^n},\qquad  dd^cG=-\partial_c\rho_{j,\varepsilon},
\] 
so we obtain that
\begin{center}
\(\displaystyle
 \int_{X_j}\log v\,\partial_c\rho_{j,\varepsilon}
 =-\int_{X_j}\log v\,dd^cG
 =-\int_{X_j}dd^c\log v\wedge G .
\)
\end{center}
A direct computation yields that
\begin{center}
\(\displaystyle
 \begin{aligned}
 dd^c\log v
 &=\frac{i}{2\pi}\bigl(\partial A-\overline{\partial A}\bigr)
    -\frac{v-1}{v}\,dd^c\varphi_{Q_j,\varepsilon}\\
 &\quad+\frac{i e^{-\varphi_{Q_j,\varepsilon}}}{2\pi v^2}
       D'w
      \wedge \overline{D'w}\\
 &\quad-\frac{i e^{-\varphi_{Q_j,\varepsilon}}}{2\pi v^2}
             \partial\bar w\wedge\bar\partial w .
 \end{aligned}
\)
\end{center}
We have no uniform estimate for the $(1,0)$-part
\(D'w=\partial w-w\partial\varphi_{Q_j,\varepsilon}\).
Fortunately, its sign
is nonpositive:
\begin{center}
\(\displaystyle
 \frac{i e^{-\varphi_{Q_j,\varepsilon}}}{2\pi v^2}
       D'w\wedge\overline{D'w}\wedge G
 \geq0 .
\)
\end{center}
For the $(0,1)$-part, $h+C_*\lesssim W$ in \eqref{tw:e:domination} yields that
\begin{center}
\(\displaystyle
 \begin{aligned}
 \left|\int_{X_j}-\frac{i e^{-\varphi_{Q_j,\varepsilon}}}{2\pi v^2}
       \partial\bar w\wedge\bar\partial w\wedge G\right|
       &=\left|\int_{X_j}\frac{(h+C_*)e^{-\varphi_{Q_{j},\varepsilon}}}{2\pi v^2}i \partial\bar w\wedge\bar\partial w\wedge \frac{n((\beta_j)_{U_{j,\varepsilon}})^{n-1}}{\int_{X_j}\beta_j^n} \right| \\
 &=\int_{X_j}\frac{h+C_*}{2\pi v^2}
   |\bar\partial w|^2_{(\beta_j)_{U_{j,\varepsilon}}}
   e^{-\varphi_{Q_j,\varepsilon}}\rho_{j,\varepsilon}\\
 &\lesssim \mathcal D(w).
 \end{aligned}
\)
\end{center}
For the curvature term, using $h+C_*\geq0$ and $\frac{v-1}{v}\leq1$ we get
\begin{center}
\(\displaystyle
 \begin{aligned}
 &\left|\int_{X_j}\frac{v-1}{v}\,dd^c\varphi_{Q_j,\varepsilon}
                                      \wedge G\right|\\
 &\quad=\left|\int_{X_j}\frac{v-1}{v}(h+C_*)
          \Delta_{j,\varepsilon}\varphi_{Q_j,\varepsilon}
                         \,\rho_{j,\varepsilon}\right|\\
 &\quad\leq \sup_{X_j}(h+C_*)
        \int_{X_j}|\Delta_{j,\varepsilon}\varphi_{Q_j,\varepsilon}|
                         \,\rho_{j,\varepsilon}
       =:I_{j,\varepsilon}(c).
 \end{aligned}
\)
\end{center}
$\sup_{c\in[0,C]}I_{j,\varepsilon}(c)\lesssim t$ has been proved in \eqref{tw:e:divisor-errors}.

For the two remaining terms, 
\begin{center}
\(\displaystyle
 \begin{aligned}
 \int_{X_j}\frac{i}{2\pi}\partial A\wedge G
 &=\int_{X_j}\frac{i}{2\pi} A\wedge\partial G\\
 &=\int_{X_j}\frac{i}{2\pi} A\wedge\partial h\wedge
    \frac{n((\beta_j)_{U_{j,\varepsilon}})^{n-1}}
         {\int_{X_j}\beta_j^n},\\
 -\int_{X_j}\frac{i}{2\pi}\overline{\partial A}\wedge G
 &
 =\overline{\int_{X_j}\frac{i}{2\pi}\partial A\wedge G}.
 \end{aligned}
\)
\end{center}
To apply Cauchy--Schwartz, we need to estimate norms of $A$ and $\partial h$.
\begin{center}
\(\displaystyle
 \begin{aligned}
 |A|_{(\beta_j)_{U_{j,\varepsilon}}}
 &=\frac{\sqrt{v-1}}{v}\,
   |\bar\partial w|_{(\beta_j)_{U_{j,\varepsilon}}}
               e^{-\varphi_{Q_j,\varepsilon}/2}\\
 &\leq\frac12|\bar\partial w|_{(\beta_j)_{U_{j,\varepsilon}}}
               e^{-\varphi_{Q_j,\varepsilon}/2}.
 \end{aligned}
\)
\end{center}
By \eqref{tw:e:gradient} and the fact that $e^h\lesssim W$, we obtain
\begin{center}
\(\displaystyle
 \begin{aligned}
 \int_{X_j}|\partial h|^2_{(\beta_j)_{U_{j,\varepsilon}}}
                         W^{-1}\rho_{j,\varepsilon}
 &\lesssim\int_{X_j}e^{-h}
       |\partial h|^2_{(\beta_j)_{U_{j,\varepsilon}}}
                         \rho_{j,\varepsilon}
 \leq 2\pi n e^{C_6}.
 \end{aligned}
\)
\end{center}
Then we can deduce that
\begin{center}
\(\displaystyle
 \begin{aligned}
 &\left|\int_{X_j}\frac{i}{2\pi}\partial A\wedge G\right|
  +\left|\int_{X_j}\frac{i}{2\pi}\bar\partial\overline A\wedge G\right|\\
 &\quad\leq \frac{1}{\pi}\int_{X_j}|A|_{(\beta_j)_{U_{j,\varepsilon}}}
             |\partial h|_{(\beta_j)_{U_{j,\varepsilon}}}
                          \rho_{j,\varepsilon}\\
 &\quad\leq\frac{1}{2\pi}\int_{X_j}|\bar\partial w|_{(\beta_j)_{U_{j,\varepsilon}}}
         e^{-\varphi_{Q_j,\varepsilon}/2}
         |\partial h|_{(\beta_j)_{U_{j,\varepsilon}}}
                          \rho_{j,\varepsilon}\\
 &\quad\leq \frac{\mathcal D(w)^{1/2}}{2\pi}
       \left(\int_{X_j}|\partial h|^2_{(\beta_j)_{U_{j,\varepsilon}}}
              W^{-1}\rho_{j,\varepsilon}\right)^{1/2}
 \lesssim \mathcal D(w)^{1/2}.
 \end{aligned}
\)
\end{center}
As a result,
\begingroup
\makeatletter\@fleqnfalse\makeatother
\begin{equation}\label{tw:e:transport-log}
 \int_{X_j}\log v\,\partial_c\rho_{j,\varepsilon}
 \leq C'\bigl(\mathcal D(w)^{1/2}+\mathcal D(w)\bigr)
             +I_{j,\varepsilon}(c),
\end{equation}
\endgroup
\(C'\) is a uniform constant independent of $t,k,j,\varepsilon$.
Inequality \eqref{tw:e:transport-log} holds for every \(w\in W^{1,2}(X_j,Q_j)\) by a standard approximation argument.
So we take \(w=s_{Q_j}\chi(H_{j,\varepsilon})-\sigma\), then
\begin{center}
\(\displaystyle
 \mathcal D(w)
 \lesssim S_{j,\varepsilon}(c).
\)
\end{center}
Inequality \eqref{tw:e:transport-log} then implies that
\begin{center}
\(\displaystyle
 \int_{X_j}\log v\,\partial_c\rho_{j,\varepsilon}
 \leq C'\bigl(S_{j,\varepsilon}(c)^{1/2}
     +S_{j,\varepsilon}(c)\bigr)+I_{j,\varepsilon}(c).
\)
\end{center}

As a conclusion, the first term in \eqref{tw:e:transport-derivative} satisfies
\begin{center}
\(\displaystyle
 \begin{aligned}
 &\int_{X_j}\chi_1(H_{j,\varepsilon})\,\partial_c\rho_{j,\varepsilon}\\
 &\quad\leq\frac{1}{\log 2}\left(
     \int_{X_j}\log v\,\partial_c\rho_{j,\varepsilon}
     +C'S_{j,\varepsilon}(c)^{1/2}+J_{j,\varepsilon}(c)\right)\\
 &\quad\leq C'\bigl(S_{j,\varepsilon}(c)^{1/2}+S_{j,\varepsilon}(c)
              +I_{j,\varepsilon}(c)+J_{j,\varepsilon}(c)\bigr).
 \end{aligned}
\)
\end{center}
This together with the earlier estimate \eqref{eq:second term} yields that
\begingroup
\makeatletter\@fleqnfalse\makeatother
\begin{equation}\label{tw:e:transport-bound}
 \begin{aligned}
 &\frac{d}{dc}\int_{X_j}\chi_1(H_{j,\varepsilon})\,\rho_{j,\varepsilon}\\
 &\quad\leq C'\bigl(S_{j,\varepsilon}(c)^{1/2}+S_{j,\varepsilon}(c)
             +I_{j,\varepsilon}(c)+J_{j,\varepsilon}(c)
             +\rho_{j,\varepsilon}(\mathcal S_{j,\varepsilon})\bigr)\\
 &\quad\leq C'\bigl((\delta_t^{\,1-1/p}+t)^{1/2}+\delta_t^{\,1-1/p}+t\bigr).
 \end{aligned}
\end{equation}
\endgroup
The error terms $S_{j,\varepsilon}(c),\rho_{j,\varepsilon}(\mathcal{S}_{j,\varepsilon}),I_{j,\varepsilon}(c),J_{j,\varepsilon}(c)$ are controlled in \eqref{tw:e:smooth-shell}, \eqref{tw:e:divisor-errors}.

Since $\chi_1=0$ on $(-\infty,R]$, 
\eqref{tw:e:smooth-shell} yields
\begin{center}
\(\displaystyle
 \int_{X_j}\chi_1(H_{j,\varepsilon}(0))\,\rho_{j,\varepsilon}(0)
 \leq\rho_{j,\varepsilon}(0)\{H_{j,\varepsilon}(0)>R-2\}\lesssim \delta_t^{1-1/p}+t.
\)
\end{center}
\eqref{tw:e:transport-bound} then implies
\[
\int_{X_j}\chi_1(H_{j,\varepsilon}(C))\,\rho_{j,\varepsilon}(C)\leq C^{\prime\prime}(\delta_t^{1-1/p}+t)^{1/2}.
\]
Since \(\chi_1=1\) on \([R+1,\infty)\), we can conclude that
\begin{equation}\label{tw:e:tail}
 \sup_{k\geq1}\,\,\rho_{j,\varepsilon}(C)
            \{H_{j,\varepsilon}(C)>R+1\}\longrightarrow0,\qquad t\downarrow0.
\end{equation}

\smallskip\noindent\emph{The second $L^\infty$ estimate of $u_{j,\varepsilon}$.}
From now on we work at \(c=C\). Take a smooth cutoff function \(0\leq\xi\leq1\), $\xi=0$ on \((-\infty,R+1]\) and $\xi=1$ on \([R+2,\infty)\). Put
\[
a_{t,k}:=t+\int_{X_j}\xi(H_{j,\varepsilon})\rho_{j,\varepsilon},
 \qquad m_t:=\sup_{k\geq1}a_{t,k}.
\]
By \eqref{tw:e:tail}, 
\[
0<a_{t,k}\leq m_t\longrightarrow0.
\]
On \(X_j\) we solve the following Monge--Amp\`ere equation
\begin{equation}\label{tw:e:auxiliary}
 \frac{(\beta_j+dd^cv_{j,\varepsilon})^n}{\int_{X_j}\beta_j^n}
 =\frac{1}{a_{t,k}}\left(
       \xi(H_{j,\varepsilon})\rho_{j,\varepsilon}
       +t\,\frac{\beta_j^n}{\int_{X_j}\beta_j^n}\right),
\end{equation}
\(v_{j,\varepsilon}\) is chosen so that the $\theta_t$-psh function \(V_{j,\varepsilon}\) defined by
\(\pi_j^*V_{j,\varepsilon}=\pi_j^*\varphi_j+v_{j,\varepsilon}\) satisfies \(\sup_X V_{j,\varepsilon}=0\).
Recall that $\rho_{j,\varepsilon}=\pi_j^*\mathcal M_j(u_{j,\varepsilon})$ and $\frac{\beta_j^n}{\int_{X_j}\beta_j^n}=\pi_j^*\mathcal{M}_j(\varphi_j)$,
therefore equation \eqref{tw:e:auxiliary} corresponds to the following equation on $X$:
\[
 a_{t,k}\mathcal M_j(V)
 =\xi(u_{j,\varepsilon}-\psi_j)\mathcal M_j(u_{j,\varepsilon})
       +t\mathcal M_j(\varphi_j).
\]
This clearly implies that $a_{t,k}\mathcal M_j(V_{j,\varepsilon})+(1-\xi(u_{j,\varepsilon}-\psi_j))\mathcal M_j(u_{j,\varepsilon})\geq \mathcal M_j(u_{j,\varepsilon})$.
If  \(1-\xi(u_{j,\varepsilon}-\psi_j)>0\) then  \(u_{j,\varepsilon}-\psi_j\leq R+2\), \eqref{tw:e:base} and \eqref{tw:e:upper} give us
\[
\bigl(1-\xi(u_{j,\varepsilon}-\psi_j)\bigr)\mathcal M_j(u_{j,\varepsilon})
= (1-\xi(u_{j,\varepsilon}-\psi_j))e^{u_{j,\varepsilon}-V_j+C(u_{j,\varepsilon
}-\psi_j)}\nu_{j,\varepsilon}
\leq e^{C_6+C(R+2)}\nu_{j,\varepsilon}.
\]
As a consequence,
\begin{equation}\label{tw:e:auxiliary-bound}
 \mathcal M_j(u_{j,\varepsilon})
 \leq C_R\nu_{j,\varepsilon}+m_t\mathcal M_j(V_{j,\varepsilon}),
 \qquad C_R:=e^{C_6+C(R+2)} .
\end{equation}
A standard capacity argument then leads us to the $L^\infty$-estimate of $u_{j,\varepsilon}$. It is parallel to the previous argument with slight modifications, we provide a proof for the sake of the completeness.
Put \(r_t:=m_t^{1/n}\) and we may assume \(r_t\leq1/2\). This time we introduce
\[
 V_*:=r_tV_{j,\varepsilon}+(1-r_t)V_j,\qquad
 A_l:=\{u_{j,\varepsilon}<V_*-l\}.
\]
For a candidate $\theta_t$-psh \(\varphi\) for \(\operatorname{Cap}_j\) and
\(0<a\leq1-r_t\), let
\[
 v_a:=r_tV_{j,\varepsilon}+(1-r_t-a)V_j+a\varphi,\qquad
 B_l:=\{u_{j,\varepsilon}<v_a-l\}.
\]
Again \(V_*-a\leq v_a\leq V_*\), hence
\(A_{l+a}\subset B_l\subset A_l\). 
Since $v_a\sim u_{j,\varepsilon}$, the comparison principle gives us
\begin{align*}
 r_t^n\int_{B_l}\mathcal M_j(V_{j,\varepsilon})+a^n\int_{B_l}\mathcal M_j(\varphi)
 &\leq\int_{B_l}\mathcal M_j(v_a)\\
 &\leq\int_{B_l}\mathcal M_j(u_{j,\varepsilon})\\
 &\leq C_R\nu_{j,\varepsilon}(B_l)
             +m_t\int_{B_l}\mathcal M_j(V_{j,\varepsilon}).
\end{align*}
Note that unlike in the first $L^\infty$ estimate of $u_{j,\varepsilon}$, here we keep the term $r_t^n\int_{B_l}\mathcal M_j(V_{j,\varepsilon})$. 
This makes $\int_{B_\ell}\mathcal{M}_j(V_{j,\varepsilon})$ on both sides cancel since \(r_t^n=m_t\). As a result we obtain that
\begin{equation}\label{tw:e:second-cap}
 a^n\operatorname{Cap}_j(A_{l+a})\leq C_R\nu_{j,\varepsilon}(A_l).
\end{equation}

 \(V_*\leq0\) implies that
\(A_l\subset\{u_{j,\varepsilon}<-l\}\).
Since $\sup_Xu_{j,\varepsilon}\geq-C_6$ by \eqref{tw:e:H},
it follows from \eqref{tw:e:skoda} that
\[
 dV(A_l)\le A_0 e^{-a_0(l-C_6)} .
\]
Taking \(a=1/4\) in \eqref{tw:e:second-cap} and using uniform integrability
\eqref{tw:e:weighted-small}, we obtain that
\begin{equation}\label{tw:e:second-seed}
 4^{-n}\operatorname{Cap}_j(A_{l+1/4})
 \leq C_R(dV(A_l)+t)\le C_RA_0( e^{-a_0(\ell-C_6)}+t).
\end{equation}
On the other hand, taking \(g_{t,k,j,\varepsilon}(l):=\operatorname{Cap}_j(A_l)^{1/n}\), \eqref{tw:e:second-cap} and \eqref{tw:e:weighted-small} give
\[
 a\,g_{t,k,j,\varepsilon}(l+a)\leq (C_RC_\gamma)^{1/n}
 \exp\!\left(-\frac{1}{n\,g_{t,k,j,\varepsilon}(l)^{n\gamma}}\right),
 \qquad \forall\,0<a\leq1-r_t.
\]
There is a constant $\delta_0<1/4$ independent of $(t,k,j,\varepsilon)$ so that
for any \(0<x\leq\delta_0\),
\[
(C_RC_\gamma)^{1/n}
\exp\left(-\frac1{nx^{n\gamma}}\right)
\leq\frac12x^{3/2}.
\]
Then by \eqref{tw:e:second-seed}, for some $t_0=t_0(\delta_0)>0$ sufficiently small, $\ell_0=\ell_0(\delta_0)$ sufficiently large,
\[
\sup_{t<t_0,k,j,\varepsilon} g_{t,k,j,\varepsilon}(\ell_0)\leq\delta_0.
\]
The iteration argument then works and implies that, for some uniform \(C_{8}>0\) independent of $(t,k,j,\varepsilon)$,
$g_{t,k,j,\varepsilon}(C_{8})=0$. We then infer that
\begin{equation}\label{tw:e:second-lower}
 u_{j,\varepsilon}\geq r_tV_{j,\varepsilon}+(1-r_t)V_j-C_{8}.
\end{equation}

\smallskip\noindent\emph{Two central estimates.}
In this step we establish the central estimates \eqref{eq:exp integration} and \eqref{eq:uniform lower bound} mentioned in the introduction.
We fix some \(t<t_0\) and take \(k\to\infty\) (then \(j=j(t,k)\to\infty\)
and \(\varepsilon=\varepsilon(t,k,j)\to0\)). 
Since
\(u_{j,\varepsilon},V_{j,\varepsilon}\) are \(\theta_t\)-psh on \(X\) so that $|\sup_Xu_{j,\varepsilon}|\leq C_6$ and $\sup_XV_{j,\varepsilon}=0$, there is a subsequence $k_m$ satisfying \(\lim_{m\to\infty}u_{j,\varepsilon}=u_t,\,\lim_{m\to\infty}V_{j,\varepsilon}=V_t'\) a.e. on $X$ and in $L^1(X)$.
As we have emphasized, $V_j\to V_{\theta_t}$ and $\psi_j\to V_\theta$ in $L^1(X)$. Up to a subsequence, it also holds that
\[
 V_j\longrightarrow V_{\theta_t},\qquad
 \psi_j\longrightarrow V_\theta\qquad\text{a.e. on }X.
\]
Since \(b_{j,\varepsilon}\geq1\) almost everywhere, equation \eqref{tw:e:base} gives
\begin{equation}\label{eq:integral bound}
    \int_X e^{(1+C)u_{j,\varepsilon}-C\psi_j}\,dV
 \leq\int_X e^{(1+C)u_{j,\varepsilon}-C\psi_j}
                       b_{j,\varepsilon}\,dV=1.
\end{equation}
Taking limit in \eqref{tw:e:second-lower}, \eqref{eq:integral bound}, Fatou's lemma then implies that
\begin{align}
 \qquad \qquad u_t\geq r_tV_t'+(1-r_t)V_{\theta_t}-C_{8},\label{tw:e:up}\\
 \int_X\exp\bigl((1+C)u_t-CV_\theta\bigr)\,dV\leq1.
 \label{tw:e:down}
\end{align}

\smallskip\noindent\emph{Convergence of the exponential integration.}
Fix \(m>0\). In this step we determine $C$. We choose \(C>m\) so that \(m/(C-m)\leq a_0\), where $a_0$ is the uniform integrability exponent in \eqref{tw:e:skoda}. 
Then we pick \(t\) small enough so that \((1+C)r_t\leq1\).
It is clear that
\[
 \sup_X V_t'=0,\qquad
 \int_X e^{-a_0 V_t'}dV+\int_X e^{-a_0V_{\theta_t}}dV\leq 2A_0.
\]
Put
\[
 W_t:=\bigl(1-(1+C)r_t\bigr)V_{\theta_t}+(1+C)r_t V_t'.
\]
By Jensen's inequality, \(\int_X e^{-a_0 W_t}dV\leq 2A_0\). Multiplying
\eqref{tw:e:up} by \(1+C\), we get
\[
 C(V_{\theta_t}-V_\theta)
 \leq (1+C)u_t-CV_\theta+(1+C)C_{8}-W_t .
\]
Hence by \eqref{tw:e:down} and H\"older's inequality,
\begin{equation}\label{tw:e:exp-gap}
 \begin{aligned}
 &\int_X e^{m(V_{\theta_t}-V_\theta)}\,dV\\
 &=\int_X e^{\frac{m}{C}C(V_{\theta_t}-V_\theta)}\,dV\\
 &\quad\leq \int_X e^{\frac{m}{C}\bigl((1+C)u_t-CV_\theta\bigr)} \,e^{\frac{m}{C}\bigl((1+C)C_8-W_t\bigr)}\,dV\\
 &\quad\leq  e^{\frac{m(1+C)C_{8}}{C}}
  \left(\int_X e^{(1+C)u_t-CV_\theta}\,dV\right)^{\frac{m}{C}}
  \left(\int_X e^{-\frac m{C-m}\,W_t}\,dV\right)^{1-\frac{m}{C}}\\
 &\quad \leq e^{\frac{m(1+C)C_{8}}{C}} (2A_0)^{1-m/C} <\infty .
 \end{aligned}
\end{equation}
Since \(m\) is arbitrary, $V_{\theta_t}\geq V_\theta$, dominated convergence theorem implies that for any $q>1$,
\[
 \int_X |e^{m(V_{\theta_t}-V_\theta)}-1|^q\,dV\longrightarrow0,\qquad t\downarrow0.
\]
In particular we can take \(p'=p/(p-1)\), where
\(e^{-\varrho}\in L^p(X,dV)\). It follows that
\[
 \int_X |e^{m(V_{\theta_t}-V_\theta)}-1| e^{-\varrho}dV
 \leq\|e^{-\varrho}\|_{L^p(dV)}
     \|e^{m(V_{\theta_t}-V_\theta)}-1\|_{L^{p'}(dV)}
 \longrightarrow0 .
\]

\smallskip\noindent\emph{Convergence of Lelong numbers.}
We keep notations as previous. For every $m>0$, we claim that
\begin{equation}\label{tw:e:uniform-lelong}
 0\leq\nu(V_\theta,x)-\nu(V_{\theta_t},x)\leq\frac{n}{m},
 \qquad x\in X,\quad 0<t\leq t_m .
\end{equation}
We work at $x$ such that \(\nu:=\nu(V_\theta,x)>0\), then
\(V_\theta(z)\leq\nu\log|z|^2+O(1)\) in a coordinate ball centered at $x=0$. The integrability \eqref{tw:e:exp-gap} gives us
\[
 \int_{|z|<r}e^{mV_{\theta_t}(z)}|z|^{-2m\nu}\,d\lambda(z)\leq C_m<\infty.
\]
At a given point $z\in B(0,r/2)$, submean inequality then implies that
\begin{align*}
    e^{mV_{\theta_t}(z)}
 &\leq C_{m}|z|^{-2n}\int_{B(z,|z|/2)}e^{mV_{\theta_t}(w)}\,d\lambda(w)\\
 &\leq C_{m}|z|^{-2n}\int_{B(z,|z|/2)}e^{mV_{\theta_t}(w)}|w|^{-2m\nu} \bigl(\frac{3|z|}{2}\bigr)^{2m\nu}\,d\lambda(w)
 \leq C'_{m}|z|^{2m\nu-2n}.
\end{align*}
By definition we get \(\nu(V_{\theta_t},x)\geq\nu-n/m\) and \eqref{tw:e:uniform-lelong} is proved. 
The proof of Theorem~\ref{tw:thm:end} is therefore complete.
\end{proof}

\section{Proofs of Theorem~\ref{thm:dlt} and Theorem~\ref{thm:inrto DHP,FG}}
In this section we prove two dlt type extension theorems in Section~\ref{sec:intro}.

Let us recall the basic setting.
$Y$ is a compact normal K\"ahler variety, $\Delta_Y$ is an effective divisor such that  $(Y,\Delta_Y)$ is dlt.
Let $\pi:X\to Y$ be a log resolution and we define $F:=\pi^*(K_Y+\Delta_Y)=K_X+\Delta_X$ where $\operatorname{Supp}\Delta_X$ has simple normal crossings and its coefficients are all $\leq1$.
We decompose $\Delta_X=S+B-E$ where $S$ consists of all components with coefficient one, $B$ is the klt part and $-E$ is the negative part, $E$ is $\pi$-exceptional.
Let $h_{\min}=e^{-\varphi_{\min}}$ be the metric with minimal singularities on $F+E$.
Since $F=\pi^*(K_Y+\Delta_Y)$ and $E$ is $\pi$-exceptional,
there is a decomposition
\[
\varphi_{\min}=\varphi_F+\varphi_E
\]
where $e^{-\varphi_E}$ is the canonical metric on $\OO_X(E)$ and $e^{-\varphi_F}$ is the metric with minimal singularities on $\OO_X(F)$.

A key point of the pluricanonical extension is to prove that $\varphi_F$ has zero Lelong number everywhere.
As a consequence of the Lelong numbers approximation Theorem~\ref{thm:main}, we obtain following result.

\begin{theorem}\label{thm:zero Lelong on F}
    In the above setting, if $F$ is nef and $F-aS$ is pseudoeffective for some $a>0$, then $\varphi_F$ has zero Lelong number everywhere.
\end{theorem}
\begin{proof}
We take a closed positive current $T\in c_1(F-aS)$ and fix some small $\delta>0$.
It is clear that
\[
K_X+(1-a\delta)S+B=F+E-a\delta S=(1-\delta)F+E+\delta(F-aS).
\]
Hence $\alpha_\delta:=c_1(K_X+(1-a\delta)S+B)$ is pseudoeffective. By Theorem~\ref{tw:thm:end},
\begin{equation}\label{eq:convergence of lelong}
   \lim_{t\downarrow0} \nu(T_{\min,\alpha_\delta+t[\omega]})=\nu(T_{\min,\alpha_\delta}). 
\end{equation}
On the other hand, $F$ is nef gives some K\"ahler form $\omega_{\delta,t}\in (1-\delta)c_1(F)+t[\omega]$.
Therefore
\[
\omega_{\delta,t}+[E]+\delta T\in (1-\delta)c_1(F)+t[\omega]+c_1(E)+\delta c_1(F-aS)=\alpha_\delta+t[\omega].
\]
It follows that $\nu(T_{\min,\alpha_\delta+t[\omega]},x)\leq \nu(E,x)+\delta\nu(T,x)$ for every $x\in X$.
By \eqref{eq:convergence of lelong},
\[
\nu(T_{\min,\alpha_\delta},x)\leq\nu(E,x)+\delta\nu(T,x).
\]
Since $E$ is $\pi$-exceptional, we get to know $T_{\min,\alpha_\delta}+a\delta[S]-[E]$ is a closed positive current in $c_1(F)$.
Since $\varphi_F$ has minimal singularities, we obtain that
\[
\nu(\varphi_F,x)\leq\nu(T_{\min,\alpha_\delta})+a\delta\nu(S,x)-\nu(E,x)
\leq \delta\bigl(\nu(T,x)+a\nu(S,x)\bigr).
\]
Letting $\delta\downarrow0$, the proof is complete. 

\end{proof}

As a corollary, we obtain the K\"ahler version of \cite[Theorem~5.1]{CP26}.

\begin{theorem}\label{tw:cor:dlt}
Let $(Y,\Delta_Y)$ be a compact K\"ahler $\mathbb{Q}$-factorial dlt pair. Assume that
$K_Y+\Delta_Y$ is nef and that $K_Y+(1-\delta)\Delta_Y$
is pseudoeffective for some $\delta\in(0,1)$.
With the notations as before, $\varphi_F$ has zero Lelong number everywhere.
\end{theorem}
\begin{proof}
    $(Y,\Delta_Y)$ is a $\mathbb{Q}$-factorial dlt pair implies that $(Y,0)$ is klt.
    By decomposition $K_X+S+B=\pi^*(K_Y+\Delta_Y)+E$,
    $\pi(S)\subset \operatorname{Supp}(\Delta_Y)$.
    In particular, there is some $a_0>0$ so that $\pi^*\Delta_Y\geq a_0 S$.
    Then $F-a_0\delta S=\pi^*(K_Y+\Delta_Y)-a_0\delta S=\pi^*(K_Y+(1-\delta)\Delta_Y)+\delta(\pi^*\Delta_Y-a_0S)$ is pseudoeffective. The conclusion then follows from Theorem~\ref{thm:zero Lelong on F}.
\end{proof}

The rest of the proof of Theorem~\ref{thm:dlt} follows the argument
of Cao--P\u{a}un in \cite[Theorem~5.4]{CP26} with minor
modifications. 
Their Steps~1 and~2 carry over verbatim.
In Step~3, we replace the global Bergman kernel approximation of $\varphi_F,\varphi_\delta$ by using \cite[Theorem~3.2]{DP04}, \cite[Theorem~1.1]{Dem92}.
There exist quasi-plurisubharmonic functions with analytic singularities so that
\[
 \varphi_{F,k}\downarrow\varphi_{F},\qquad
 \varphi_{\delta,\ell}\downarrow\varphi_\delta,
\]
and $dd^c\varphi_{F,k}\geq-\omega/k$ and $dd^c\varphi_{\delta,\ell}\geq-\omega/\ell$.
Since $\varphi_{F}$ has zero Lelong numbers everywhere by Theorem~\ref{tw:cor:dlt}, $\varphi_{F,k}$ are all smooth on $X$.

Since $\varphi_F$ has minimal singularities, we may assume
\[
 \varphi_\delta+\delta\varphi_{\pi^*\Delta_Y}
 \leq\varphi_{F,\min}-1.
\]
as in \cite[equation~(69)]{CP26}. 
For each fixed $k$, the functions
\[
 \varphi_{\delta,\ell}+\delta\varphi_{\pi^*\Delta_Y}
      -\varphi_{F,k}
\]
are upper semicontinuous and decrease to a function bounded from above by $-1$. Hence for some $\ell=\ell(k)\geq k$ large enough,
\[
 \varphi_{\delta,\ell(k)}+\delta\varphi_{\pi^*\Delta_Y}
 \leq\varphi_{F,k}
 \qquad\text{on }X.
\]
We relabel $\varphi_{\delta,\ell(k)}$ as $\varphi_{\delta,k}$ and obtain \cite[equation~(75)]{CP26}. 
The rest of Step~3 and Step~4 works well.
In Step~5, we take $Z_k$ to be the union of the support of
$\pi^*\Delta_Y+B+E$ and the pole set of $\varphi_{\delta,k}$.
Then we can apply the twisted $L^2$ estimate in \cite[Proposition~1.3]{CDM17} as \cite{CP26}.
The proof is therefore complete.

\vspace{0.2cm}
Another application of the Lelong number approximation Theorem~\ref{thm:main} is the K\"ahler version of Demailly--Hacon--P\u{a}un \cite[Conjecture~1.3]{DHP13} and
Fujino--Gongyo \cite[Conjecture~5.8]{FG14} of the pluricanonical extension of dlt pairs.

\begin{theorem}[=Theorem~\ref{thm:inrto DHP,FG}]\label{thm:DHP,FG}
Let $(Y,\Delta_Y)$ be a compact K\"ahler dlt pair. Assume that $K_Y+\Delta_Y$ is nef and that
\[
 K_Y+\Delta_Y\sim_{\mathbb{Q}}D\geq0,\qquad
 T:=\lfloor\Delta_Y\rfloor\subset\operatorname{Supp}D.
\]
Then the restriction map
\[
 H^0\bigl(Y,\mathcal O_Y(m(K_Y+\Delta_Y))\bigr)
 \longrightarrow
 H^0\bigl(T,\mathcal O_Y(m(K_Y+\Delta_Y))|_T\bigr)
\]
is surjective for every integer $m\geq2$ such that
$m(K_Y+\Delta_Y)$ is Cartier.
\end{theorem}

\begin{proof}
We first prove that
\begin{equation}\label{e:FG-zero-lelong}
 \nu(\varphi_F,x)=0,\qquad x\in X.
\end{equation}
Since $(Y,\Delta_Y)|_{Y\backslash T}$ is klt, we have
$\pi(S)\subset T\subset\operatorname{Supp}D$.
Hence for some small rational $a>0$,
$\pi^*D\geq aS$.
We see that $F-aS\sim_{\mathbb Q}\pi^*D-aS$ which is effective. Theorem~\ref{thm:zero Lelong on F} then implies \eqref{e:FG-zero-lelong}.

We now apply the injectivity theorem of Zhou--Zhu
\cite[Theorem~2.1]{ZZ22} to prove the pluricanonical extension.
\begin{theorem}[{\cite[Theorem~2.1]{ZZ22}}]\label{thm:ZZ}
Let $X$ be a holomorphically convex K\"ahler manifold and
$(L,h_L)$, $(M,h_M)$ be two holomorphic line bundles on $X$
equipped with singular Hermitian metrics $h_L$ and $h_M$,
respectively. Assume that
\begin{enumerate}
 \item[(i)] $\sqrt{-1}\Theta_{L,h_L}\geq0$,
 \item[(ii)] $\sqrt{-1}\Theta_{L,h_L}
 \geq b\sqrt{-1}\Theta_{M,h_M}$ for some $b>0$
\end{enumerate}
in the sense of currents on $X$.
Let $s$ be a nonzero global holomorphic section of $M$
satisfying
\[
 \sup_{\Omega}|s|_{h_M}<+\infty
\]
for every relatively compact subset $\Omega\Subset X$.
Then the map
\[
 \begin{aligned}
 H^q\bigl(X,\mathcal O_X(K_X\otimes L)
             \otimes\mathcal I(h_L)\bigr)
 &\xrightarrow{\ \beta\ }
 H^q\bigl(X,\mathcal O_X(K_X\otimes L\otimes M)
             \otimes\mathcal I(h_Lh_M)\bigr)
 \end{aligned}
\]
induced by tensoring with $s$ is injective for every $q\geq0$.
\end{theorem}

For any line bundle $N$ on $X$, we consider the short exact
sequence
\[
 0\longrightarrow\mathcal O_X(N-S)
 \xrightarrow{\ \otimes s_S\ }
 \mathcal O_X(N)
 \longrightarrow\mathcal O_X(N)|_S
 \longrightarrow0,
\]
where $s_S$ denotes the canonical section of $\mathcal O_X(S)$.
To prove $H^0(X,N)\to H^0(S,N|_S)$ is surjective, it suffices to show that
\begin{equation}\label{e:FG-injectivity}
 H^1(X,N-S)\xrightarrow{\ \otimes s_S\ }H^1(X,N)
\end{equation}
is injective.

Put
\[
 G:=\lceil E\rceil,\qquad
 \Xi:=B+G-E.
\]
Since $B$ and $E$ have no common components,
$\Xi$ is an effective $\mathbb{Q}$-divisor with simple normal
crossings and $\lfloor\Xi\rfloor=0$.
Taking $N=mF+G$, we have
\[
 N-S=K_X+(m-1)F+\Xi.
\]

Recall that $\pi(S)\subset \operatorname{Supp}(D)$ and $F\sim_{\mathbb{Q}}\pi^*D$. 
We can infer that for a sufficiently
divisible $k$, there exists a section
$s\in H^0(X,kF)$ such that
\[
 \operatorname{div}(s)=k\pi^*D\geq S.
\]
We apply Zhou--Zhu's Theorem~\ref{thm:ZZ} to line bundles
\[
 L:=(m-1)F+\Xi,\qquad M:=kF,
\]
equipped with the singular Hermitian metrics
\[
 h_L:=e^{-(m-1)\varphi_F-\varphi_\Xi},
 \qquad h_M:=e^{-k\varphi_F},
\]
where $e^{-\varphi_\Xi}$ is the canonical metric of $\Xi$.
It is easy to see that
\[
 \begin{aligned}
 \frac{\sqrt{-1}}{2\pi}\Theta_{L,h_L}
 &=(m-1)dd^c\varphi_F+[\Xi]\\
 &\geq(m-1)dd^c\varphi_F\\
 &=\frac{m-1}{k}\frac{\sqrt{-1}}{2\pi}\Theta_{M,h_M}
 \geq0.
 \end{aligned}
\]
Moreover, since
$\varphi_F$ has minimal singularities, we obtain
\[
 \frac1k\log|s|^2\preccurlyeq\varphi_F,
\]
hence
\[
 \sup_X|s|^2e^{-k\varphi_F}<+\infty.
\]
Since $\lfloor\Xi\rfloor=0$ and $\operatorname{Supp}\Xi$
has simple normal crossings, we have
$e^{-\varphi_\Xi}\in L^p$ for some $p>1$.
On the other hand, using $\varphi_F$ has zero Lelong number everywhere, we get $e^{-q\varphi_F}$ is integrable
for every $q>0$. H\"older's inequality then implies that
\[
 \mathcal I(h_L)=\mathcal I(h_Lh_M)=\mathcal O_X.
\]
As a conslusion, we obtain the injectivity of
\[
 H^1(X,mF+G-S)
 \xrightarrow{\ \otimes s\ }
 H^1(X,(m+k)F+G-S).
\]

Since $\operatorname{div}(s)\geq S$, we can write
$s=s_S\otimes v$ for some $v\in H^0(X,kF-S)$.
The above map is therefore the composition of the following
two maps
\[
 H^1(X,mF+G-S)
 \xrightarrow{\ \otimes s_S\ }
 H^1(X,mF+G)
 \xrightarrow{\ \otimes v\ }
 H^1(X,(m+k)F+G-S).
\]
Therefore the first one is injective. Consequently, 
\[
 H^0(X,mF+G)\longrightarrow H^0(S,(mF+G)|_S)
\]
is surjective.

Finally, we pick an arbitrary section
\[
 u\in H^0\bigl(T,\mathcal O_Y(m(K_Y+\Delta_Y))|_T\bigr).
\]
Let $s_G$ be the canonical section of $\mathcal O_X(G)$.
By the previous extension result, there exists a section
$U\in H^0(X,mF+G)$ such that
\[
 U|_S=(\pi|_S)^*u\otimes s_G|_S.
\]
Since $G$ is effective and $\pi$-exceptional, the meromorphic section $\frac{U}{s_G}$ of $mF$ descends to a holomorphic section $\tilde u$ of $m(K_Y+\Delta_Y)$.
This proves that $U=\pi^*\tilde{u}\otimes s_G$.
Since $G,S$ have no common components and the strict transform of every component of $T$ is contained in $S$, we conclude that $\widetilde u|_T=u$.
The proof is complete.
\end{proof}
\begin{remark}
     $H^0(X,mF)\to H^0(S,mF|_S)$ is also surjective. In fact let $v\in H^0(S,mF|_S)$, then $v\otimes (s_G|_S)\in H^0(S,(mF+G)|_S)$ and there exists some $U\in H^0(X,mF+G)$ so that $U|_S=v\otimes (s_G|_S)$.
    As before, $U=\pi^*\tilde u\otimes s_G$ for some $u\in H^0(Y,m(K_Y+\Delta_Y))$. This proves $(\pi^*\tilde{u})|_S=v$.
\end{remark}

\end{document}